\documentclass[12pt]{amsart}
\pdfoutput=1

\usepackage[margin=1in,footskip=24pt]{geometry}
\usepackage{amsmath,amsthm,amssymb}
\usepackage{mathtools}
\usepackage{esint}
\usepackage{enumitem}
\usepackage{needspace}
\usepackage{verbatim}
\usepackage{color}
\usepackage{microtype}
\UseMicrotypeSet[expansion]{basictext}

\definecolor{refblue}{rgb}{0,0.42,1}
\usepackage[
  colorlinks=true,
  linkcolor=refblue,
  citecolor=red,
  urlcolor=refblue
]{hyperref}
\usepackage[abbrev,alphabetic]{amsrefs}

\allowdisplaybreaks[1]
\numberwithin{equation}{section}

\newtheorem{thm}{Theorem}[section]
\newtheorem{lemma}[thm]{Lemma}
\newtheorem{cor}[thm]{Corollary}
\newtheorem{prop}[thm]{Proposition}
\newtheorem{knownthm}{Theorem} 

\theoremstyle{definition}
\newtheorem{defin}[thm]{Definition}
\newtheorem{defn}[thm]{Definition}

\theoremstyle{remark}
\newtheorem{rem}[thm]{Remark}

\usepackage[noabbrev]{cleveref}
\crefalias{thm}{theorem}
\crefalias{knownthm}{theorem}
\AddToHook{env/lemma/begin}{\crefalias{thm}{lemma}}
\AddToHook{env/cor/begin}{\crefalias{thm}{corollary}}
\AddToHook{env/prop/begin}{\crefalias{thm}{proposition}}
\AddToHook{env/defin/begin}{\crefalias{thm}{definition}}
\AddToHook{env/defn/begin}{\crefalias{thm}{definition}}
\AddToHook{env/example/begin}{\crefalias{thm}{example}}
\AddToHook{env/rem/begin}{\crefalias{thm}{remark}}

\newcommand{\N}{\mathbb{N}}
\newcommand{\R}{\mathbb{R}}
\newcommand{\C}{\mathbb{C}}
\newcommand{\Z}{\mathbb{Z}}

\newcommand{\A}{\mathcal{A}}
\newcommand{\BB}{\mathcal{B}}
\newcommand{\DD}{\mathcal{D}}
\newcommand{\FF}{\mathcal{F}}
\newcommand{\KK}{\mathcal{K}}
\newcommand{\SSS}{\mathcal{S}}
\newcommand{\XX}{\mathfrak{X}}

\DeclareMathOperator{\conv}{conv}
\DeclareMathOperator{\dist}{dist}
\DeclareMathOperator*{\esssup}{ess\,sup}

\makeatletter
\newcommand{\Biggerl}{\mathopen\bBigg@{3.1}}
\newcommand{\Biggerr}{\mathclose\bBigg@{3.1}}
\makeatother

\DeclareFontFamily{U}{mathx}{}
\DeclareFontShape{U}{mathx}{m}{n}{<-> mathx10}{}
\DeclareSymbolFont{mathx}{U}{mathx}{m}{n}
\DeclareMathAccent{\widecheck}{\mathord}{mathx}{"71}

\newcommand{\inclusionsim}[2]{%
  \vcenter{\offinterlineskip
    \setbox0=\hbox{$#1\sim$}%
    \hbox{$#1#2$}%
    \kern.3\ht0
    \copy0
    \kern-.3\ht0
  }%
}
\DeclareRobustCommand{\subsim}{\mathrel{\mathpalette\inclusionsim\subset}}
\DeclareRobustCommand{\supsim}{\mathrel{\mathpalette\inclusionsim\supset}}

\title{\(A_\infty\) and sharp off-diagonal extrapolation~for~matrix~weights}
\author{Cody Waters}

\address{Cody Waters, Department of Mathematics, Washington University in St.~Louis,\hfil\break 1~Brookings Drive, St.~Louis, MO 63130, USA}
\email{codyw@wustl.edu}

\subjclass[2020]{Primary 42B25; Secondary 42B35}
\keywords{convex set-valued functions, convex body maximal operators, off-diagonal inequalities, Muckenhoupt weights, $A_\infty$ weights, matrix weights, Rubio de Francia extrapolation, sharp constants}

\begin{document}

\begin{abstract}
    We prove $A_\infty$ and sharp off-diagonal extrapolation for matrix weights. We achieve this by introducing a new family of convex body maximal operators that use convex set-valued $L^s$ averages for some $s \in (0,\infty)$ instead of $L^1$ averages. These operators have corresponding $\A_p$ classes and new convex body Rubio de Francia algorithms, which are used to prove the new extrapolation theorems. We also give several applications, including multilinear extrapolation with separate weights and some vector-valued estimates involving matrix $A_\infty$ weights.
\end{abstract}

\maketitle

\begin{section}{Introduction}\label{intro}

    \looseness=-1 Rubio de Francia's extrapolation theorem is a basic tool for weighted norm inequalities. It deduces weighted $L^p$ bounds for all $1 < p < \infty$ from bounds for a single exponent. In \cite{BC26}, it was extended to matrix weights, whose theory was developed in the 1990s by Nazarov, Treil, and Volberg with motivation from stationary processes and Toeplitz operators (see \cite{Cru25}). In this paper, we prove two important variants of this theorem for matrix weights: $A_\infty$ and sharp off-diagonal extrapolation. These results bring the theory of linear extrapolation on matrix-weighted Lebesgue spaces in line with its scalar counterpart. Both results follow from a single extrapolation theorem that makes use of a new family of convex body maximal operators.

    Off-diagonal extrapolation can be motivated by the many important operators in harmonic analysis that map $L^p$ to $L^q$ with $p \neq q$. For example, if $0 < \alpha < n$, $1 < p < n/\alpha$, and $1/q = 1/p - \alpha/n$, then the Riesz potential $I_\alpha$ and its commutators with $\mathrm{BMO}$ functions map $L^p$ to $L^q$ (see \cite{Cha82} for the commutators). The Riesz potentials are especially useful because their boundedness implies the Sobolev embedding theorem (see \cite{Ste70}*{Chapter~V}). Their weighted bounds are also used to study degenerate elliptic equations (see \cite{FKS82}), and \cite{IM19} studies degenerate elliptic systems with matrix weights. Off-diagonal extrapolation reduces weighted estimates for such operators to a single pair of exponents. This reduction has been useful in proving sharp weighted bounds for the Riesz potential in \cite{LMPT10}.

    \looseness=-1 For matrix weights, the right condition for the boundedness of the Riesz potentials and the fractional Christ--Goldberg maximal operator is the off-diagonal $\A_{p,q}$ condition (see \cite{IM19}*{\mbox{Theorem~1.3}, Theorem~1.4, and Corollary~3.2} and \cite{CI22}*{Lemma~4.3}). Under this condition, quantitative bounds for the Riesz potentials and their commutators were proved in \cite{CLM26}*{\mbox{Theorem~1.2} and Theorem~1.3}, and sharp bounds for the Riesz potentials and a sharp Sobolev inequality were proved in \cite{YYZ26}*{Theorem~1.1 and Theorem~1.2}. Extrapolation with this condition is identified as an open problem in \cites{Cru25, CS25, CS26}, and our \Cref{thm:offdiagextrap} resolves it.

    In contrast to Riesz potentials, the case $q < p$ arises in multilinear extrapolation. If a bilinear operator $T$ maps $L^{p_1} \times L^{p_2}$ to $L^q$ with $1 < p_1, p_2 < \infty$ and $1/q = 1/p_1 + 1/p_2$, then for each fixed $f_2$, the linear operator $f_1 \mapsto T(f_1,f_2)$ maps $L^{p_1}$ to $L^q$ with $q < p_1$. In this way, multilinear extrapolation can be reduced to off-diagonal extrapolation by fixing all but one function (see \cite{Duo11}*{Theorem~6.1}, \cite{LMO20}). Off-diagonal extrapolation with $q < p$ was proved for scalar weights in \cite{Duo11}*{Theorem~5.1}. \Cref{thm:offdiagextrap} does not require $p \leq q$, so it also addresses the problem raised in \cite{CS26}*{Remark~1.8} of whether this case extends to matrix weights.

    We now state our first main result. We work with pairs of convex set-valued functions, and estimates for an operator $T$ correspond to the pairs $\bigl(\conv(\pm Tf), \conv(\pm f)\bigr)$. See \Cref{sec:preliminaries} for the relevant definitions and notation.

\begin{thm}\label{thm:offdiagextrap}
    Let $\mathcal{F}$ be a family of pairs of measurable convex set-valued functions $F,G\colon \R^n \rightarrow\nobreak \KK$. Fix $1 \leq p_0 \leq \infty$ and $0 < q_0,r_0 \leq \infty$. Suppose there exists a nondecreasing function $N$ such that
    \[
        \|W F\|_{L_\KK^{q_0}} \leq N\bigl([W]_{\A_{p_0,r_0}}\bigr)\,\|W G\|_{L_\KK^{p_0}}
    \]
    for all $(F,G) \in \mathcal{F}$ and all $W \in \A_{p_0,r_0}$. Then for all $1 < p < \infty$ and $0 < q,r < \infty$ with
    \[
        \frac{1}{p_0} - \frac{1}{p} = \frac{1}{q_0} - \frac{1}{q} = \frac{1}{r_0} - \frac{1}{r},
    \]
    we have
    \[
        \|W F\|_{L_\KK^{q}} \leq N'\bigl([W]_{\A_{p,r}}\bigr)\,\|W G\|_{L_\KK^{p}}
    \]
    for all $(F,G) \in \mathcal{F}$ and all $W \in \A_{p,r}$, where
    \[
        N'(t) = C\,N\Bigl( C\,t^{\max(r/r_0,\,p'/p_0')} \Bigr).
    \]
\end{thm}

The case $r = q$ of \Cref{thm:offdiagextrap} gives the $\A_{p,q}$ condition used for Riesz potentials. The dependence on the weight characteristic agrees with the sharp scalar bounds proved in \cite{LMPT10}*{Theorem~2.1} for $p \leq q$ and in \cite{Duo11}*{Theorem~5.1} in general (where the characteristics are normalized differently). As in other extrapolation theorems for matrix weights, the starting exponents can be endpoints, including $\infty$ (see \cite{BC26}*{Theorem~1.4}, \cite{CS26}*{Theorem~1.3}).

As an application of off-diagonal extrapolation with $r = p$, we prove multilinear extrapolation for separate matrix $\A_p$ weights and more general bases than cubes, such as rectangles (see \Cref{thm:multivar}). For cubes, \cite{KLN26} covers the larger class of weights satisfying a joint condition.

In the linear off-diagonal setting, Cruz-Uribe and \c{S}irin \cite{CS26}*{Theorem~1.3} previously proved the following extrapolation theorem with a different weight condition.

\begin{knownthm}\label{poweroffdiag}
    Let $T$ be a sublinear operator on $\R^d$-valued functions on $\R^n$ and fix $1 \leq s < \infty$.
    Suppose that for some $1 \leq p_0 \leq q_0 \leq \infty$ with
    \[
        \frac{1}{p_0} - \frac{1}{q_0} = \frac{1}{s'},
        \qquad r_0 = \frac{q_0}{s},
    \]
    there is a positive increasing function $N$ such that
    \[
        \|W_0 Tf\|_{L^{q_0}}
        \leq N\bigl([W_0^s]_{\A_{r_0}}\bigr)\,\|W_0 f\|_{L^{p_0}}
    \]
    for every matrix weight $W_0$ with $W_0^s \in \A_{r_0}$ and every $f$ with $W_0 f \in L^{p_0}$.
    Then for all $1 < p \leq q < \infty$ with
    \[
        \frac{1}{p} - \frac{1}{q} = \frac{1}{s'},
        \qquad r = \frac{q}{s},
    \]
    we have
    \[
        \|W Tf\|_{L^q}
        \leq N'\bigl([W^s]_{\A_r}\bigr)\,\|W f\|_{L^p}
    \]
    for every matrix weight $W$ with $W^s \in \A_r$ and every $f$ with $W f \in L^p$, where
    \[
        N'(t) = C_1\,N\Bigl( C_2\,t^{\max(r/r_0,\,r'/r_0')} \Bigr)
    \]
    with $C_1 = C_1(p_0,q_0,p,q)$ and $C_2 = C_2(p_0,q_0,p,q,n,d)$.
\end{knownthm}

The characteristics in \Cref{poweroffdiag} are the usual matrix $\A_p$ characteristics of $W^s$ (see \cite{BC26}). For scalar weights, $W^s \in \A_{q/s}$ is equivalent to the off-diagonal $\A_{p,q}$ condition, so \Cref{poweroffdiag} and the case $r = q$ of \Cref{thm:offdiagextrap} are both natural generalizations of the scalar theorem. For $d > 1$ and $s > 1$, however, the two conditions are quite different. The condition $W^s \in \A_{q/s}$ is strictly stronger (see \cite{KNV26}*{Proposition~1.5}), while $W \in \A_{p,q}$ is both necessary and sufficient for the boundedness of the Riesz potentials (see \cite{CI22}*{Lemma~4.3} and \cite{IM19}*{Theorem~1.4}). \Cref{thm:offdiagextrap} uses the $\A_{p,q}$ condition directly, without taking powers of $W$.

We now turn to $A_\infty$ extrapolation. While $A_p$ weights govern the boundedness of many operators, the weaker $A_\infty$ condition is often enough to compare two operators, and such comparisons typically hold for the full range of exponents $0 < p < \infty$. For example, if $T$ is a Calder\'on--Zygmund operator and $M$ is the Hardy--Littlewood maximal operator, then
\[
    \|w\,Tf\|_{L^p} \leq C\bigl([w^p]_{A_\infty}\bigr)\,\|w\,Mf\|_{L^p}
\]
\looseness=-1 for all $0 < p < \infty$ and all scalar weights $w$ with $w^p \in A_\infty$ \cite{CF74}. Such comparisons can be an intermediate step in proving that an operator is bounded. For example, $\|w\,Mf\|_{L^p}$ is controlled by $\|wf\|_{L^p}$ when $1 < p < \infty$ and $w^p \in A_p$. The $A_\infty$ extrapolation theorem, introduced in \cite{CMP04}, proves these comparisons for every $0 < p < \infty$, including $p \leq 1$, starting from a single exponent. It also yields vector-valued estimates in the full exponent range.

In the multilinear setting, $A_\infty$ estimates are even more important in proving that operators are bounded. If a bilinear operator maps $L^{p_1} \times L^{p_2}$ to $L^q$ as above, then $q$ can be less than $1$, and under the natural condition on the weights, the weight on the output space is in $A_\infty$ but not necessarily in $A_q$, even when $q \geq 1$ \cite{LOP+09}*{Theorem~3.6}. This is still enough to control multilinear singular integrals by the multilinear maximal operator (see \cite{LOP+09}*{Corollary~3.8}), which is bounded under the same condition on the weights. In the multi-parameter setting, weighted bounds for multilinear singular integrals rely on multilinear square function estimates, which are proved using $A_\infty$ lower bounds for linear square functions (see \cite{LMV21}*{Section~5}, and \cite{ALM23} for commutators). In the matrix-weighted case, the weight on the output space also satisfies an $A_\infty$ condition (see \cite{KN26}*{Proposition~4.7}), so $A_\infty$ extrapolation for matrix weights is a natural tool there as well.

We now state our second main result, which is $A_\infty$ extrapolation for matrix $A_{p,\infty}$ weights.

\begin{thm}\label{thm:aiextrap}
    Let $\mathcal{F}$ be a family of pairs of measurable convex set-valued functions $F,G\colon \R^n \rightarrow\nobreak \KK$. Fix $0 < p_0 < \infty$. Suppose there exists a nondecreasing function $N$ such that
    \[
        \|W F\|_{L_\KK^{p_0}} \leq N\bigl([W]_{A_{p_0,\infty}}\bigr)\,\|W G\|_{L_\KK^{p_0}}
    \]
    for all $(F,G) \in \mathcal{F}$ and all $W \in A_{p_0,\infty}$. Then for every $0 < p < \infty$ there exists a nondecreasing function $N' = N'_{p_0,p,n,d,N}$ such that
    \[
        \|W F\|_{L_\KK^{p}} \leq N'\bigl([W]_{A_{p,\infty}}\bigr)\,\|W G\|_{L_\KK^{p}}
    \]
    for all $(F,G) \in \mathcal{F}$ and all $W \in A_{p,\infty}$.
\end{thm}

\Cref{thm:aiextrap} generalizes classical $A_\infty$ extrapolation to matrix weights, including the full range of exponents $0 < p < \infty$. The $\C^d$-valued version of this theorem already follows from \cite{KLN26} (see \Cref{rem:aiextrapspecialcase}), but our argument works for more general bases (see \Cref{thm:unification}). More importantly, since our formulation is convex set-valued, it self-improves to $\ell^q$-valued estimates for $0 < q < \infty$ (see \Cref{thm:vvextrap,thm:aivvextrap}). We give two applications with matrix $A_{p,\infty}$ weights: $\ell^q$-valued lower bounds on square functions (see \Cref{thm:aisflowerbound}), and an $\ell^q$-valued extension of the equivalence proved in \cite{BHYY26} for Triebel--Lizorkin-type sequence spaces (see \Cref{thm:triebellizorkinequiv}). The second uses vector-valued bounds for maximal operators of Christ--Goldberg type (see \Cref{thm:vvmaximalbounds}).

\Cref{thm:offdiagextrap,thm:aiextrap} both follow from a more general extrapolation theorem, \Cref{thm:unification}. The main ingredient is a new family of convex body maximal operators with corresponding Rubio de Francia algorithms. To motivate the construction, we recall how $A_\infty$ extrapolation can be proved for scalar weights.

First, one shows that if $0 < s < p_0 < \infty$ and $\| w f \|_{L^{p_0}} \leq C\bigl([w^{p_0}]_{A_{p_0/s}}\bigr)\,\| w g \|_{L^{p_0}}$, then the same holds for any $p \in (s,\infty)$. Since $\| w h \|_{L^{p}} =\nobreak \| h^s \|_{L^{p/s}(w^p)}^{1/s}$, this is equivalent to the classical extrapolation theorem for $f^s$ and $g^s$. Then, since $w^p \in A_\infty$ if and only if $w^p \in A_{p/s}$ for some $s > 0$, applying this result with $s$ small enough yields $A_\infty$ extrapolation.

There are two major obstacles to carrying out this argument for matrix weights. First, it takes powers of $f$ and $g$, which does not make sense for convex set-valued functions. Second, the reduction to the classical theorem, which requires $1 < p < \infty$, also takes powers of the weights, and for matrix weights this changes the weight condition.

We avoid these issues by proving an analogue of this $s$-dependent extrapolation theorem directly for matrix weights. Note that if a scalar weight satisfies $w^p \in A_{p/s}$, the natural maximal operator associated with $w$ is
\[
    M_{\mathrm{sc}}^s f(x) \coloneqq \sup_{Q \ni x}\, \bigl\langle |f|^s \bigr\rangle_Q^{1/s},
    \qquad 0 < s < \infty.
\]
Motivated by this, we introduce a weight class $\A_{p}^{s}$ and a corresponding convex body maximal operator $M^s$, neither of which involves powers of matrices. In the scalar case, $w \in \A_p^s$ if and only if $w^p \in A_{p/s}$, and $M^s = \conv(\pm M_{\mathrm{sc}}^s)$. When $s = 1$, $M^s$ is the maximal operator used in \cite{BC26}. We then use $M^s$ to construct a new convex body Rubio de Francia algorithm. To define $M^s$, we need the $L^s$ average of a convex set-valued function for $0 < s < \infty$. This notion has been studied in \cite{Fir67}. Convex body $L^s$ averages for $s \geq 1$, defined via duality, have also appeared in the matrix weight literature (see \cite{DHL20}*{(6.1)}), but the case $s < 1$ seems to be new in this context.

In \Cref{sec:lrintegrals}, we develop some basic properties of these averages. In \Cref{sec:aprweights}, we introduce the $\A_{p}^{s}$ classes and the maximal operator $M^s$, and show that for the basis of cubes or rectangles, $M^s$ satisfies $L_\KK^p(W) \rightarrow L_\KK^p(W)$ estimates for $W \in \A_{p}^{s}$, which is crucial for proving extrapolation. In \Cref{sec:extrapolation}, we prove a more general off-diagonal extrapolation theorem for full matrix Muckenhoupt bases (see \Cref{def:mmb}), and show that \Cref{thm:offdiagextrap,thm:aiextrap} are essentially special cases. For \Cref{thm:offdiagextrap}, this is because the $\A_{p,r}$ condition is equivalent to $\A_r^s$ for a suitable choice of $s$. In \Cref{sec:applications}, we prove the applications discussed above.

\subsection*{Acknowledgements}
    This material is based upon work supported by the National Science Foundation Graduate Research Fellowship Program under Grant No.~DGE 2139839. Any opinions, findings, and conclusions or recommendations expressed in this material are those of the author and do not necessarily reflect the views of the National Science Foundation. The author would like to thank Brett Wick for useful discussions on matrix weights and feedback on the paper.

\subsection*{AI Statement}
    The author originally developed the mathematics in this paper with no nontrivial AI assistance. AI audits of preliminary writeups found some minor errors and an incorrect assumption. The author fixed the mathematical errors, while AI made only routine corrections, such as fixing typos and stating omitted hypotheses. AI was also used to search the literature and to draft and edit parts of the exposition, including the introduction.

\end{section}

\begin{section}{Preliminaries}\label{sec:preliminaries}
    $\KK^d$ is the set of nonempty, closed, convex, symmetric subsets of $\R^d$. We will often omit $d$ when it is clear from the context. Also, $\KK(S)$ will denote the smallest set in $\KK$ containing $S$. For a set $S \subset \R^d$, we use $|S|$ to denote $\sup_{w \in S} |w|$. For $Q \subset \R^n$, we will also use $|Q|$ to refer to the measure of $Q$, but it will always be clear from the context which one we mean. For $S_1, S_2 \subset \R^d$, we use the notation $S_1 \subsim S_2$ to mean that there exists $C \geq 0$ so that $S_1 \subset C S_2$, and that $C$ can only depend on ambient constants such as $n,d,p,s,$ etc. The relation $\supsim$ is defined similarly, and $S_1 \approx S_2$ means $S_1 \subsim S_2$ and $S_1 \supsim S_2$.

    \Needspace*{6\baselineskip}
    We let $\SSS_d$ denote the positive definite, self-adjoint, real matrices on $\R^d$. A matrix weight is a measurable function $W\colon \R^n \rightarrow \SSS_d$.
    If $W$ is a matrix weight, $0 < p \leq \infty$, and $F\colon \R^n \rightarrow \KK$ is measurable, we define
    \[
        \|F\|_{L_\KK^p(W)} \coloneqq
        \biggl( \int_{\R^n}\, \bigl|W(x) F(x)\bigr|^p \, dx \biggr)^{1/p}
    \]
    with the usual modification for $p=\infty$. If $W = I_{d \times d}$, we omit $W$ from the notation. For the definition of measurability of set-valued functions, see \cite{BC26}*{Definition~3.1} or \cite{RW98}*{Definition~14.1}. For a matrix weight $W$, we write
    \[
        [W]_{\A_{p,r}} \coloneqq
        \sup_{\text{cubes }Q}\,
        \Biggl( \fint_Q\,
            \biggl( \fint_Q\, \bigl\|W^{-1}(y) W(x)\bigr\|^{p'} \, dy \biggr)^{r/p'}
        \, dx \Biggr)^{1/r}
    \]
    with the usual modification if $r = \infty$ or $p=1$ and
    \[
        [W]_{A_{p,\infty}} \coloneqq \sup_{\text{cubes } Q}
        \exp\Biggl( \fint_Q
            \log\biggl( \fint_Q\, \bigl\|W(x) W^{-1}(y)\bigr\|^p \, dx \biggr)
        \, dy \Biggr)
    \]
    for the weight characteristics appearing in \Cref{thm:offdiagextrap,thm:aiextrap}. These characteristics come from \cite{IM19} and \cite{BYYH26}*{Definition~3.1}, which use a different normalization: our $W$ corresponds to their $W^{1/r}$ and $W^{1/p}$, respectively. Also, our $\A_{p,r}$ characteristic differs from the $A_{p,r}$ characteristic of \cite{IM19} by a power of $r$. We will actually prove extrapolation for more general bases than cubes. By a basis $\BB$ on $\R^n$, we mean a collection of nonempty open sets with finite measure that covers $\R^n$. We take $\N$ to start at $0$.
\end{section}

\begin{section}{\texorpdfstring{$L^s$}{Lˢ} Integrals of Convex Set-Valued Functions}\label{sec:lrintegrals}
To define the maximal operator $M^s$, we need an $L^s$ integral for convex set-valued functions. There are two key properties we want. First, the integral should be a convex set, so that $M^s F$ is again a convex set-valued function and we can iterate $M^s$ to get a Rubio de Francia algorithm. Second, the size of the integral should be comparable to the scalar $L^s$ (quasi)norm of $|F|$ (see \Cref{thm:integralbasics}~(3)), so that estimates on convex set-valued integrals are equivalent to estimates on scalar integrals.

For $s \geq 1$ and a vector-valued function $f$, the $L^s$ average over a cube $Q$ is defined by duality in \cite{DHL20}*{(6.1)} as the set of all $\fint_Q f \varphi$, where $\varphi$ is a scalar function with $\bigl(\fint_Q |\varphi|^{s'}\bigr)^{1/s'} \leq 1$. This approach doesn't work for $s < 1$ since there is no $L^s$ duality in this range. Instead, we use the scalar $L^s$ (quasi)norms of $F$ in each direction, which make sense for all $0 < s < \infty$. When $s \geq 1$ and $F = \conv(\pm f)$, it is not hard to check that our definition gives the same averages as in \cite{DHL20}, but we won't need this fact.

\begin{defin}
    Given $0 < s < \infty$, a measure space $\Omega$, and a measurable function $F\colon \Omega \rightarrow\nobreak \KK^d$,~define
    \[
        P \coloneqq \Biggl\{ w \in \R^d :
            \biggl( \int_\Omega\, \bigl|F(x) \cdot w\bigr|^s \, dx \biggr)^{1/s} \leq 1
        \Biggr\}
    \]
    and
    \[
        \int_{\Omega,L^s} F \coloneqq P^\circ
        \coloneqq \Bigl\{ v \in \R^d : \sup_{w \in P} |v \cdot w| \leq 1 \Bigr\}.
    \]
    Here $F(x) \cdot w \coloneqq \{ v \cdot w : v \in F(x) \} \subset \R$, so $|F(x) \cdot w| = \sup_{v \in F(x)} |v \cdot w|$. Note that $\int_{\Omega,L^s} F \in \KK$. The set $P$, which we call the predual of $\int_{\Omega,L^s} F$, is clearly symmetric, and a straightforward limiting argument shows that it is always closed. However, if $s < 1$, $P$ need not be convex. When $\Omega$ has the counting measure, we use the notation
    \[
        \sum_{i \in \Omega,\,\ell^s} V_i \coloneqq \int_{\Omega,L^s} i \mapsto V_i.
    \]
\end{defin}

\begin{prop}\label{thm:integralbasics}
    If $\Omega$ is a $\sigma$-finite measure space, $F,G\colon \Omega \rightarrow \KK$ are measurable, and $M$ is an invertible $d \times d$ matrix, then
    \begin{enumerate}[topsep=.5em,itemsep=.5em,beginpenalty=10000,midpenalty=10000]
        \item $\displaystyle M \int_{\Omega,L^s} F = \int_{\Omega,L^s} M F$,
        \item $\displaystyle
            \int_{\Omega,L^s} (F + G)
            \subsim \KK\biggl( \int_{\Omega,L^s} F \cup \int_{\Omega,L^s} G \biggr)$, and
        \item $\displaystyle
            \biggl( \int_\Omega |F|^s \biggr)^{1/s}
            \lesssim \biggl| \int_{\Omega,L^s} F \biggr|
            \leq \biggl( \int_\Omega |F|^s \biggr)^{1/s}$.
    \end{enumerate}
\end{prop}
\begin{proof}
    \textbf{1:}\enspace If $P$ is the predual of the first integral and $P_M$ the predual of the second, then
    \begin{align*}
        M \int_{\Omega,L^s} F
            &= \Bigl\{ M w : \sup_{v \in P} |w \cdot v| \leq 1 \Bigr\}
             = \Bigl\{ w : \sup_{v \in P}\, \bigl|M^{-1} w \cdot v\bigr| \leq 1 \Bigr\}\\
            &= \Bigl\{ w : \sup_{v \in P}\, \bigl|w \cdot (M^{-1})^{t} v\bigr| \leq 1 \Bigr\}.\\
        \intertext{Also,}
        P_M^\circ
            &= \Bigl\{ w : \sup_{v \in P_M} |w \cdot v| \leq 1 \Bigr\}
             = \Bigl\{ w : \sup_{v \in (M^t)^{-1}(P)} |w \cdot v| \leq 1 \Bigr\}\\
            &= \Bigl\{ w : \sup_{v \in (M^{-1})^{t}(P)} |w \cdot v| \leq 1 \Bigr\}
             = M \int_{\Omega,L^s} F.
    \end{align*}

    \medskip
    \noindent\textbf{2:}\enspace Here, $F+G$ means the $\ell^1$ sum. Observe that for $A,B \in \KK$, $A + B = \KK(\{ a + b : a \in A,\,\allowbreak b \in\nobreak B \})$, so $F + G$ is measurable by \cite{RW98}*{Proposition~14.11(c) and Proposition~14.2}. Let $P_F$ and $P_G$ be the corresponding preduals of $\int_{\Omega, L^s} F$ and $\int_{\Omega, L^s} G$. First, suppose $w \in P_F \cap P_G$. Then
    \[
        \biggl( \int_\Omega\, \bigl|(F + G) \cdot w\bigr|^s \biggr)^{1/s}
        \leq \biggl( \int_\Omega\, \bigl(|F \cdot w| + |G \cdot w|\bigr)^s \biggr)^{1/s}
        \leq 2^{\max(1,1/s)},
    \]
    which shows $P_F \cap P_G \subset 2^{\max(1,1/s)} P_{F+G}$. Now by the quasi-triangle inequality and Carath\'eodory's theorem on convex hulls \cite{Mat02}*{\mbox{Theorem~1.2.3}}, we have $\KK(P_F) \subsim P_F$ and $\KK(P_G) \subsim P_G$. Thus~$P_{F+G} \supsim \mbox{$\KK(P_F) \cap \KK(P_G)$}$. Taking polar sets and using the duality $(H^\circ)^\circ = H$ for $H \in \KK$ \mbox{\cite{BC26}*{Theorem~2.8(c)}},~we~have
    \begin{align*}
        \int_{\Omega,L^s} (F + G)
            &\subsim \bigl(\KK(P_F) \cap \KK(P_G)\bigr)^\circ\\
            &= \KK\bigl(\KK(P_F)^\circ \cup \KK(P_G)^\circ\bigr)\\
            &= \KK\biggl( \int_{\Omega,L^s} F \cup \int_{\Omega,L^s} G \biggr).
    \end{align*}
    \Needspace*{5\baselineskip}

    \medskip
    \noindent\textbf{3:}\enspace The second inequality is straightforward. For the first inequality, we first prove it under the additional assumptions that
    \[
        \inf_{|w| = 1}\, \biggl( \int_\Omega |F \cdot w|^s \biggr)^{1/s} > 0
    \]
    and
    \[
        \int_\Omega |F|^s < \infty.
    \]
    In this case, $w \mapsto \bigl( \int_\Omega |F \cdot w|^s \bigr)^{1/s}$ is a quasinorm and we can choose a reducing operator $A_F$ for it. (Note that a reducing operator exists even if $s < 1$; see \cite{KN26}*{Proposition~2.4}.) We claim that
    \[
        \int_{\Omega,L^s} F \approx A_F\,\overline{B(0,1)}.
    \]
    By (1), it suffices to show that
    \[
        \int_{\Omega,L^s} A_F^{-1} F \approx \overline{B(0,1)}.
    \]
    If $S$ is the predual of this integral, we have
    \[
        S = \Biggl\{ w :
            \biggl( \int_{\Omega}\, \bigl|F \cdot A_F^{-1} w\bigr|^s \biggr)^{1/s} \leq 1
        \Biggr\},
    \]
    but since $\bigl( \int_\Omega | F \cdot A_F^{-1} w|^s \bigr)^{1/s} \approx |w|$, we have $S \approx \overline{B(0,1)}$, so also $S^\circ \approx \overline{B(0,1)}$. Now we have
    \[
        \biggl| \int_{\Omega,L^s} F \biggr|
        \gtrsim \|A_F\|
        \gtrsim \sum_{j=1}^d |A_F e_j|
        \gtrsim \sum_{j=1}^d\, \biggl( \int_\Omega |F \cdot e_j|^s \biggr)^{1/s}
        \gtrsim \biggl( \int_\Omega |F|^s \biggr)^{1/s}.
    \]
    To remove our additional assumptions on $F$, note that as long as $\Omega$ is nontrivial we can choose $H\colon \Omega \rightarrow \KK$ with $\int_\Omega |H|^s = 1$ and
    \[
        \inf_{|w| = 1}\, \biggl( \int_\Omega |H \cdot w|^s \biggr)^{1/s} > 0.
    \]
    Also, we can apply $\sigma$-finiteness to obtain a nondecreasing sequence of sets $\{ E_n \}_{n \in \N}$ with finite measure and $\bigcup_{n \in \N} E_n = \Omega$, and write $F_n = (1_{E_n} F) \cap \overline{B(0,n)}$ so that $\int_\Omega |F_n|^s < \infty$. By the special case we just proved, for any $\epsilon > 0$ and $n \in \N$ we have
    \begin{align*}
        \biggl( \int_\Omega |F_n|^s \biggr)^{1/s}
            &\leq \biggl( \int_\Omega |F_n + \epsilon H|^s \biggr)^{1/s}
             \lesssim \biggl| \int_{\Omega,L^s} (F_n + \epsilon H) \biggr|\\
            &\lesssim \biggl| \int_{\Omega,L^s} F_n \cup
                            \int_{\Omega,L^s} \epsilon H \biggr|
             \leq \max\Biggl( \biggl| \int_{\Omega,L^s} F_n \biggr|,\, \epsilon \Biggr)
             \leq \max\Biggl( \biggl| \int_{\Omega,L^s} F \biggr|,\, \epsilon \Biggr),
    \end{align*}
    where we also used (1), (2), and the second inequality of (3). Now we can let $\epsilon \downarrow 0$, and then let $n \rightarrow \infty$ and apply the monotone convergence theorem to conclude.
\end{proof}

We will need the following analogue of the monotone convergence theorem for our integrals.

\begin{lemma}\label{thm:quasimct}
    If $\Omega$ is a $\sigma$-finite measure space, $\{ F_n \}_{n \in \N}$ is a sequence of measurable functions $F_n\colon \Omega \rightarrow \KK$ with $F_n \subset F_{n+1}$ pointwise a.e., and $F \coloneqq \KK\bigl( \bigcup_{n \in \N} F_n \bigr)$, then $F$ is measurable and
    \[
        \int_{\Omega,L^s} F
        \approx \KK\Biggl(\, \bigcup_{n \in \N} \int_{\Omega,L^s} F_n \Biggr).
    \]
\end{lemma}
\begin{proof}
    The measurability of $F$ follows from \cite{RW98}*{Proposition~14.11(b), Exercise~14.12(a), and Proposition~14.2}. Let $P_n$ denote the predual of $\int_{\Omega, L^s} F_n$ and similarly $P$ denote the predual of $\int_{\Omega,L^s} F$. By the monotone convergence theorem and our assumption on $\{ F_n \}_{n \in \N}$, we have $P = \bigcap_{n \in \N} P_n$. Now, by the quasi-triangle inequality and Carath\'eodory's theorem on convex hulls \cite{Mat02}*{\mbox{Theorem~1.2.3}}, we have $P_n \approx\nobreak \KK(P_n)$. Also, by \cite{Pin14}*{Theorem~20.2.5} and the bipolar identity \cite{BC26}*{Theorem~2.8(c)},
    \[
        \bigcap_{n \in \N} \KK(P_n)
        = \Biggl(\, \bigcup_{n \in \N} \KK(P_n)^\circ \Biggr)^\circ,
    \]
    which gives
    \[
        P \approx \Biggl(\, \bigcup_{n \in \N} \KK(P_n)^\circ \Biggr)^\circ,
    \]
    and taking polar sets gives
    \[
        \int_{\Omega,L^s} F
        \approx \KK\Biggl(\, \bigcup_{n \in \N} \int_{\Omega,L^s} F_n \Biggr)
    \]
    as desired.
\end{proof}

\Needspace*{5\baselineskip}
The following proposition is an analogue of Fubini's theorem for our integrals. We will need it in the proof of \Cref{thm:unification}, where the Rubio de Francia algorithm for $M^s$ involves an $\ell^s$ sum. Such a sum is an $L^s$ integral with respect to the counting measure, so the proposition lets us interchange it with the $L^s$ averages in the definition of $M^s$ to get
\[
    M^s\biggl( \,\sum_{j \in \N,\,\ell^s} F_j \biggr)
    \subsim \sum_{j \in \N,\,\ell^s} M^s F_j.
\]

\begin{prop}\label{thm:quasifubini}
    If $\Omega^1$ and $\Omega^2$ are $\sigma$-finite measure spaces, $\Omega = \Omega^1 \times \Omega^2$, and $F\colon \Omega \rightarrow \KK$ is measurable, then $x \mapsto \int_{\Omega^2, L^s} F(x, \cdot)$ and $y \mapsto\nobreak \int_{\Omega^1, L^s} F(\cdot,y)$ are~measurable and
    \[
        \int_{\Omega^1,L^s} \int_{\Omega^2,L^s} F
        \approx \int_{\Omega,L^s} F
        \approx \int_{\Omega^2,L^s} \int_{\Omega^1,L^s} F.
    \]
\end{prop}
\begin{proof}
    First, we show the measurability claim. Let $\{ E_n \}_{n \in \N}$ be a nondecreasing sequence of sets with finite measure in $\Omega^2$ such that $\bigcup_{n \in \N} E_n = \Omega^2$. Define $F_n = (1_{\Omega^1 \times E_n} F) \cap \overline{B(0,n)}$ and
    \begin{align*}
        G_n(x)
            &\coloneqq \Biggl\{ w \in \R^d :
                \biggl( \int_{\Omega^2}\, \bigl|F_n(x, \cdot) \cdot w\bigr|^s \biggr)^{1/s} \leq 1
            \Biggr\},\\
        G(x)
            &\coloneqq \Biggl\{ w \in \R^d :
                \biggl( \int_{\Omega^2}\, \bigl|F(x, \cdot) \cdot w\bigr|^s \biggr)^{1/s} \leq 1
            \Biggr\}.
    \end{align*}
    Note that for any fixed $w \in \R^d$, $x \mapsto \bigl( \int_{\Omega^2} |F_n(x, \cdot) \cdot w|^s \bigr)^{1/s}$ is a measurable map from $\Omega^1$ to $\R$. Also, because each $F_n(x,\cdot)$ is absolutely $L^s$-integrable, for any fixed $x$ the map $w \mapsto \bigl( \int_{\Omega^2} |F_n(x, \cdot) \cdot w|^s \bigr)^{1/s}$ is continuous. Therefore, each $G_n$ is closed-valued and, by \cite{RW98}*{Example~14.15(b)}, each $G_n$ is measurable. Thus $G = \bigcap_{n \in \N} G_n$ is also measurable by \cite{RW98}*{Proposition~14.11(a)}. Note that $G^\circ(x) = \int_{\Omega^2, L^s} F(x,\cdot)$, so by \cite{RW98}*{Exercise~14.12(e)}, we have the first measurability claim. The other follows by symmetry.

    Now, we claim that for a $\sigma$-finite measure space $\Sigma$ and measurable $H \colon \Sigma \rightarrow \KK$, we have
    \[
        \Biggl| \biggl( \int_{\Sigma,L^s} H \biggr) \cdot w \Biggr|
        \approx \biggl( \int_\Sigma |H \cdot w|^s \biggr)^{1/s}.
    \]
    First assume that $\int_\Sigma |H|^s < \infty$. By homogeneity, we can assume $|w| = 1$. For $\epsilon > 0$, let $M_\epsilon v \coloneqq (v \cdot w) w + \epsilon v$. Then $M_\epsilon$ is invertible, so
    \begin{align*}
        \Biggl| \biggl( \int_{\Sigma,L^s} H \biggr) \cdot w \Biggr|
            &= \lim_{\epsilon \downarrow 0}\, \biggl| M_\epsilon \int_{\Sigma,L^s} H \biggr|
             = \lim_{\epsilon \downarrow 0}\, \biggl| \int_{\Sigma,L^s} M_\epsilon H \biggr|\\
            &\approx \lim_{\epsilon \downarrow 0}\,
                \biggl( \int_{\Sigma} |M_\epsilon H|^s \biggr)^{1/s}
             = \biggl( \int_{\Sigma} |H \cdot w|^s \biggr)^{1/s},
    \end{align*}
    where we used dominated convergence in the last equality. To remove the assumption $\int_\Sigma |H|^s < \infty$, we use $\sigma$-finiteness along with \Cref{thm:quasimct} to reduce to this case. Now, we apply this with $\Sigma =\nobreak \Omega^2$~to~get
    \begin{align*}
        \Biggerl( \int_{\Omega^1}\,
            \Biggl| \biggl( \int_{\Omega^2,L^s} F \biggr) \cdot w \Biggr|^s
        \Biggerr)^{1/s}
            &\approx \biggl( \int_{\Omega^1} \int_{\Omega^2} |F \cdot w|^s \biggr)^{1/s}\\
            &= \biggl( \int_{\Omega} |F \cdot w|^s \biggr)^{1/s},
    \end{align*}
    and taking polar sets gives
    \[
        \int_{\Omega^1,L^s} \int_{\Omega^2,L^s} F
        \approx \int_{\Omega,L^s} F.
    \]
    The remaining statement follows by symmetry.
\end{proof}

\end{section}

\begin{section}{Matrix \texorpdfstring{$\A_{p}^{s}$}{Aₚˢ} Weights and \texorpdfstring{$s$}{s}-Maximal Functions}\label{sec:aprweights}
    \looseness=-1 As discussed in \Cref{intro}, the proof of $A_\infty$ extrapolation for scalar weights uses the condition $w^p \in A_{p/s}$ for some $0 < s < p$. We now define the corresponding condition for matrix weights.

    \begin{defin}\label{Aprdef}
        Given $0 < s \leq p \leq \infty$ with $s < \infty$, we define $p_s'$ by $1/p + 1/p_s' = 1/s$. When~$\BB$ is a basis on $\R^n$ and $W$ is a matrix weight on $\R^n$, we define 
        \[
            [W]_{\A_{p,\BB}^s}
            \coloneqq \sup_{Q \in \BB}\,
              \Biggl( \fint_Q\,
                  \biggl( \fint_Q\, \bigl\|W^{-1}(y) W(x)\bigr\|^p \, dx \biggr)^{p_s'/p}
              \, dy \Biggr)^{1/p_s'}
        \]
        when $s < p < \infty$. When $p=s$, define
        \[
            [W]_{\A_{s,\BB}^s}
            \coloneqq \sup_{Q \in \BB} \esssup_{y \in Q}\,
              \biggl( \fint_Q\, \bigl\|W^{-1}(y) W(x)\bigr\|^s \, dx \biggr)^{1/s},
        \]
        and when $p=\infty$, define
        \[
            [W]_{\A_{\infty,\BB}^s}
            \coloneqq \sup_{Q \in \BB} \esssup_{y \in Q}\,
              \biggl( \fint_Q\, \bigl\|W(y) W^{-1}(x)\bigr\|^s \, dx \biggr)^{1/s}.
        \]
        When $s=1$, we write $\A_{p,\BB}$ for $\A_{p,\BB}^1$. When $\BB$ is the basis of cubes, we write $\A_p^s$ for $\A_{p,\BB}^s$.
    \end{defin}

    For $W \in \A_{p,\BB}^s$, reducing operators exist even when either $p$ or $p_s'$ is less than $1$ \cite{KN26}*{Proposition~2.4}. That is, there exists $A_{W,Q,p} \in \SSS_d$ with
    \[
        \bigl|A_{W,Q,p} v\bigr| \approx_{d,p}
        \biggl( \fint_Q\, \bigl|W(x) v\bigr|^p \, dx \biggr)^{1/p}
    \]
    for all $v \in \R^d$. The other relevant reducing operator is similarly denoted by $A_{W^{-1},Q,p_s'}$. This gives a reducing operator characterization of $\A_{p,\BB}^s$ and, as a consequence, we have
    \[
        [W]_{\A_{p,\BB}^{s}} \approx [W^{-1}]_{\A_{p_s', \BB}^s}.
    \]
    Also, if $\rho$ is the metric corresponding to $W$, we can use reducing operators to show that $W \in \A_{p,\BB}^s$ if and only if
    \[
        \langle \rho^* \rangle_{Q,p_s'}
        \leq C\,\langle \rho \rangle_{Q,p}^*
    \]
    uniformly over $Q \in \BB$, and the minimal $C$ is $\approx [W]_{\A_{p,\BB}^{s}}$ (even when $p = s$ or $p=\infty$).

    For scalar weights and $p \in (s,\infty)$, it is easy to see that $w \in \A_{p, \BB}^{s} \Leftrightarrow w^p \in A_{p/s, \BB}$. Thus the natural maximal operator is
    \[
        M_{\BB, \mathrm{sc}}^s f \coloneqq \sup_{Q \in \BB} 1_Q\,\bigl\langle |f|^s \bigr\rangle_{Q}^{1/s},
        \qquad 0 < s < \infty.
    \]
    If $\BB$ is a Muckenhoupt basis, this operator satisfies weighted $L^p$ estimates with respect to $w$. To extend this to the matrix weight setting, we use our definition of $L^s$ integrals of convex set-valued functions to get a convex set-valued analogue of $M_{\BB,\mathrm{sc}}^s$.

\begin{defin}\label{convexbodymaximaldef}
    Given $0 < s < \infty$, define
    \[
        M_\BB^s F(x) \coloneqq
        \KK \Biggl(
            \,\bigcup_{\substack{Q \in \BB\\ Q \ni x}}\,\langle F \rangle_{Q,s}\,
        \Biggr),
    \]
    where $\langle F \rangle_{Q,s} \coloneqq |Q|^{-1/s} \int_{Q,L^s} F$.
\end{defin}

Observe that $M_\BB^s F$ is measurable since $x \mapsto \dist\bigl(w, M_\BB^s F(x)\bigr)$ is upper semicontinuous for each $w \in \R^d$ (see \cite{RW98}*{Theorem~14.3(j)}). To run the Rubio de Francia algorithm with $M_\BB^s$, we need $L_\KK^p(W) \rightarrow L_\KK^p(W)$ estimates for this~operator.

\begin{defin}\label{def:mmb}
    $\BB$ is a full matrix Muckenhoupt basis if for any $d \in \N_{>0}$ and $0 < s < p < \infty$ we have
    \[
        \bigl\| M_\BB^s \bigr\|_{L_\KK^p(W) \rightarrow L_\KK^p(W)}
        \leq L_{p,s}\bigl([W]_{\A_{p,\BB}^s}\bigr)
    \]
    for all $W \in \A_{p,\BB}^s$, where $L_{p,s}$ is nondecreasing. ($L_{p,s}$ can also depend on $d$, but we suppress this from the~\mbox{notation}.)
\end{defin}

We use the following proposition to show that the Rubio de Francia algorithm produces weights in $\A_{s,\BB}^s$, our analogue of $A_1$.

\begin{prop}\label{a1characterization}
    If $\BB$ is a basis, $W$ is a matrix weight, and
    \[
        M_\BB^s\bigl(W(\cdot)\,\overline{B(0,1)}\bigr)(y)
        \subset L\,W(y)\,\overline{B(0,1)}
    \]
    for almost every $y \in \R^n$, then $[W]_{\A_{s,\BB}^s} \lesssim L$.
\end{prop}
\Needspace*{7\baselineskip}
\begin{proof}
    Let $Q \in \BB$. We need to show
    \[
        \esssup_{y \in Q}\,
        \biggl( \fint_Q\, \bigl\|W^{-1}(y) W(x)\bigr\|^s \, dx \biggr)^{1/s}
        \lesssim L,
    \]
    but
    \begin{align*}
        \biggl( \fint_Q\, \bigl\|W^{-1}(y) W(x)\bigr\|^s \, dx \biggr)^{1/s}
            &\approx \Bigl| \bigl\langle W^{-1}(y) W(\cdot)\,\overline{B(0,1)} \bigr\rangle_{Q,s}\, \Bigr|\\
            &= \Bigl| W^{-1}(y) \bigl\langle W(\cdot)\,\overline{B(0,1)} \bigr\rangle_{Q,s}\, \Bigr|\\
            &\leq \Bigl| W^{-1}(y) M_\BB^s \bigl(W(\cdot)\,\overline{B(0,1)}\bigr)(y) \Bigr| \leq L \quad \text{a.e.} \qedhere
    \end{align*}
\end{proof}

We will also need reverse factorization for the classes $\A_{p,\BB}^{s}$. We omit the proof, which closely follows the argument for $s=1$ in \cite{BC26}*{Proposition~8.8}. The only differences are that we replace the conjugates $q' = q_1'$ with $q_s'$, and instead of the equality $\rho(v) = \rho^{**}(v)$ for norms, we might only have $\rho(v) \approx \rho^{**}(v)$ since we may have to work with quasinorms~if~$s < 1$.

\begin{prop}\label{thm:reversefactorization}
    Given $0 < s \leq q_0, q_1 \leq \infty$ with $s < \infty$, suppose that $W_0 \in \A_{q_0,\BB}^s$ and $W_1 \in \A_{q_1,\BB}^s$ commute pointwise. Fix $0 \leq \theta \leq 1$ and define $W \coloneqq W_0^{1-\theta} W_1^\theta$. Then
    \[
        [W]_{\A_{q,\BB}^s} \lesssim [W_0]_{\A_{q_0,\BB}^s}^{1-\theta}\,[W_1]_{\A_{q_1,\BB}^s}^\theta
        \qquad\text{where}\qquad
        \frac1q = \frac{1-\theta}{q_0} + \frac{\theta}{q_1}.
    \]
\end{prop}

We now verify that cubes and rectangles are full matrix Muckenhoupt bases. We first estimate a maximal operator of Christ--Goldberg type on cubes and then transfer this estimate to the corresponding convex body maximal operator. For $s=1$, boundedness on cubes goes back to Goldberg \cite{Gol03}, and Isralowitz and Moen \cite{IM19}*{Theorem~1.3} (with $\alpha = 0$) obtained the optimal dependence on the weight characteristic. In this case, boundedness for bi-parameter rectangles was proved in \cite{Vuo24} and for general rectangles in \cite{CS25}*{Theorem~1.14}. For $0<s<p<\infty$, Kakaroumpas and Nieraeth \cite{KN26}*{Theorem~5.4} proved the Christ--Goldberg estimate on cubes in the more general multilinear setting. For the reader's convenience, we include the proofs for a single input, closely following the arguments for $s=1$.

\begin{defin}
    Given $0 < s < \infty$, define
    \[
        M_W^s f(x)
        \coloneqq \sup_{\substack{\text{cubes } Q\\ Q \ni x}}\,
          \biggl( \fint_Q\, \bigl|W(x) W^{-1}(y) f(y)\bigr|^s \, dy \biggr)^{1/s}.
    \]
\end{defin}

\begin{lemma}\label{aiestimates}
    If $0 < s < p < \infty$ and $W \in \A_{p}^s$, then
    \begin{enumerate}[topsep=.5em,itemsep=.5em]
        \item $\displaystyle
            \sup_{M \neq 0}\, \Bigl[ \bigl\|W(\cdot) M\bigr\|^p \Bigr]_{A_{\infty}^{\mathrm{FW}}}
            \lesssim [W]_{\A_{p}^{s}}^p$ and
        \item $\displaystyle
            \sup_{M \neq 0}\, \Bigl[ \bigl\|W(\cdot)^{-1} M\bigr\|^{p_s'} \Bigr]_{A_{\infty}^{\mathrm{FW}}}
            \lesssim [W]_{\A_{p}^{s}}^{p_s'}$.
    \end{enumerate}
\end{lemma}
\begin{proof}
    By \cite{BYYH26}*{Lemma~5.3}, we have 
    \[
        \sup_{M \neq 0}\, \Bigl[ \bigl\|W(\cdot) M\bigr\|^p \Bigr]_{A_{\infty}^{\mathrm{FW}}}
        \lesssim [W]_{A_{p,\infty}},
    \]
    and clearly $[W]_{A_{p,\infty}} \leq [W]_{\A_p^s}^p$.
    This proves (1), and (2) follows by duality.
\end{proof}

\begin{lemma}
    If $0 < s < p < \infty$, $W \in \A_{p}^s$, $\DD(Q)$ denotes the dyadic descendants of a cube~$Q$, and
    \[
        N_Q(x) \coloneqq \sup_{\substack{R \in \mathcal{D}(Q)\\ R \ni x}}\,
        \bigl\|W(x) A_{W^{-1},R,p_s'}\bigr\|,
    \]
    then
    \[
        \int_Q N_Q(x)^p \, dx \lesssim |Q|\,[W]_{\A_{p}^{s}}^{p}.
    \]
\end{lemma}
\begin{proof}
    See the proof of \cite{IM19}*{Lemma~3.6}.
\end{proof}

\begin{prop}
    If $0 < s < p < \infty$ and $W \in \A_{p}^s$, then
    \[
        \bigl\|M_W^s\bigr\|_{L^p \rightarrow L^p} \lesssim_{p,s,d,n} [W]_{\A_{p}^{s}}^{p/(p-s)}.
    \]
\end{prop}
\begin{proof}
    Define the auxiliary operator
    \[
        \tilde{M}_W^s f(x)
        \coloneqq \sup_{\substack{\text{cubes } Q\\ Q \ni x}}\,
          \biggl( \fint_Q\, \bigl|A_{W^{-1},Q,p_s'}^{-1} W^{-1}(y) f(y)\bigr|^s \, dy \biggr)^{1/s}.
    \]
    For $s < q < p$, we have
    \begin{align*}
        &\sup_{\substack{Q \ni x}}\,
            \biggl( \fint_Q\, \bigl|A_{W^{-1},Q,p_s'}^{-1} W^{-1}(y) f(y)\bigr|^s \, dy \biggr)^{1/s}\\
        &\qquad \leq \sup_{Q}\,
            \biggl( \fint_Q\, \bigl\|A_{W^{-1},Q,p_s'}^{-1} W^{-1}\bigr\|^{q_s'} \biggr)^{1/q_s'}
            \,M_{\mathrm{sc}}\bigl(|f|^{q}\bigr)(x)^{1/q}\\
        &\qquad = \sup_{Q}\,
            \biggl( \fint_Q\, \bigl\|W^{-1} A_{W^{-1},Q,p_s'}^{-1}\bigr\|^{q_s'} \biggr)^{1/q_s'}
            \,M_{\mathrm{sc}}\bigl(|f|^{q}\bigr)(x)^{1/q}.
    \end{align*}
    Choose
    \[
        q = \frac{\bigl(C\,[W]_{\A_{p}^{s}}^{p_s'} + 1\bigr)\,ps}
                 {C\,[W]_{\A_{p}^{s}}^{p_s'}\,s + p}
        \quad\text{so that}\quad
        \frac{q_s'}{p_s'} = 1 + \Bigl(C\,[W]_{\A_{p}^{s}}^{p_s'}\Bigr)^{-1}
        \quad\text{and}\quad
        p-q \approx [W]_{\A_{p}^{s}}^{-p_s'}.
    \]
    Now, since
    \[
        \sup_{M \neq 0}\, \Bigl[\bigl\|W^{-1}(\cdot) M\bigr\|^{p_s'}\Bigr]_{A_{\infty}^{\mathrm{FW}}}
        \lesssim [W]_{\A_{p}^{s}}^{p_s'} \quad \text{(\Cref{aiestimates})},
    \]
    we can apply \cite{HPR12}*{Theorem~2.3} to get
    \[
        \biggl( \fint_Q\, \bigl\|W^{-1} A_{W^{-1},Q,p_s'}^{-1}\bigr\|^{q_s'} \biggr)^{1/q_s'}
        \lesssim \biggl( \fint_Q\, \bigl\|W^{-1} A_{W^{-1},Q,p_s'}^{-1}\bigr\|^{p_s'} \biggr)^{1/p_s'}
        \lesssim 1.
    \]
    Since $\| M_{\mathrm{sc}} \|_{L^{p/q} \rightarrow L^{p/q}} \lesssim p/(p-q) \lesssim [W]_{\A_{p}^{s}}^{p_s'}$, we get
    \[
        \bigl\|\tilde{M}_W^s\bigr\|_{L^p \rightarrow L^p} \lesssim [W]_{\A_{p}^{s}}^{p_s'/q}.
    \]
    Note that
    \begin{align*}
        [W]_{\A_{p}^{s}}^{p_s' p/q}
            &= \Bigl( [W]_{\A_{p}^{s}}^{p_s'} \Bigr)^{
                (C\,[W]_{\A_{p}^{s}}^{p_s'}\,s + p)/(C\,[W]_{\A_{p}^{s}}^{p_s'}\,s + s)}\\
            &= [W]_{\A_{p}^{s}}^{p_s'}\,
                \Bigl( [W]_{\A_{p}^{s}}^{p_s'} \Bigr)^{
                (p-s)/(C\,[W]_{\A_{p}^{s}}^{p_s'}\,s + s)}
             \lesssim [W]_{\A_{p}^{s}}^{p_s'},
    \end{align*}
    where we used that $x^{1/x}$ is bounded for $x > 0$. Thus
    \[
        \bigl\|\tilde{M}_W^s\bigr\|_{L^p \rightarrow L^p}
        \lesssim [W]_{\A_{p}^{s}}^{p_s'/q}
        \lesssim [W]_{\A_{p}^{s}}^{p_s'/p}
        = [W]_{\A_{p}^{s}}^{s/(p-s)}.
    \]
    By monotone convergence and the $1/3$ trick, it suffices to estimate $M_W^s$ with the supremum restricted to a finite subset $\mathcal{Q}$ of a fixed dyadic grid $\mathcal{D}$. Denote the restricted operator by $M_{W,\mathcal{Q}}^s$. Let $S_j$ be the family of cubes $Q \in \mathcal{Q}$ maximal with respect to
    \[
        2^j \leq
        \biggl( \fint_Q\, \bigl|A_{W^{-1},Q,p_s'}^{-1} W^{-1}(y) f(y)\bigr|^s \, dy \biggr)^{1/s}
        < 2^{j+1}.
    \]
    Note that $\bigcup S_j \subset \bigl\{ \tilde{M}_W^s f \geq 2^j \bigr\}$. Recall that
    \[
        N_Q(x) = \sup_{\substack{R \in \mathcal{D}(Q)\\ R \ni x}}\, \bigl\|W(x) A_{W^{-1},R,p_s'}\bigr\|
    \]
    and observe that for every $x \in \R^n$ with $M_{W,\mathcal{Q}}^s f(x) > 0$, there exist an index $j$ and a cube $Q \in S_j$ containing $x$ such that
    \[
        M_{W,\mathcal{Q}}^s f(x) \lesssim 2^j N_Q(x).
    \]
    Thus
    \begin{align*}
        \bigl\|M_{W,\mathcal{Q}}^s f\bigr\|_{L^p}^p
            &\lesssim \sum_{j \in \Z} 2^{jp} \sum_{Q \in S_j} \int_Q N_Q^p\\
            &\lesssim [W]_{\A_{p}^{s}}^p \sum_{j \in \Z} 2^{jp} \sum_{Q \in S_j} |Q|
             = [W]_{\A_{p}^{s}}^p \sum_{j \in \Z} 2^{jp}\,\Bigl| \bigcup S_j \Bigr|\\
            &\leq [W]_{\A_{p}^{s}}^p \sum_{j \in \Z} 2^{jp}\,
                \Bigl| \bigl\{ \tilde{M}_W^s f \geq 2^j \bigr\} \Bigr|
             \lesssim [W]_{\A_{p}^{s}}^p\,\bigl\|\tilde{M}_W^s f\bigr\|_{L^p}^p,
    \end{align*}
    which combines with our estimate on $\tilde{M}_W^s$ to give
    \[
        \bigl\|M_{W,\mathcal{Q}}^s\bigr\|_{L^p \rightarrow L^p} \lesssim [W]_{\A_{p}^{s}}^{p/(p-s)}. \qedhere
    \]
\end{proof}

\begin{thm}\label{thm:cubesarebasis}
    The set of cubes on $\R^n$ is a full matrix Muckenhoupt basis with
    \[
        L_{p,s}(t) \lesssim_{p,s,d,n} t^{p/(p-s)}.
    \]
\end{thm}
\begin{proof}
    This is equivalent to unweighted estimates for
    \begin{align*}
        M_{W,\mathrm{cs}}^s F(x)
            &\coloneqq W(x)\, \KK \Biggl(
                \,\bigcup_{Q \ni x}\,\bigl\langle W^{-1}(\cdot) F(\cdot) \bigr\rangle_{Q,s}\, \Biggr)\\
            &= \KK \Biggl(
                \,\bigcup_{Q \ni x}\,\bigl\langle W(x) W^{-1}(\cdot) F(\cdot) \bigr\rangle_{Q,s}\, \Biggr),
            \qquad 0 < s < \infty.
    \end{align*}
    By the measurable John ellipsoid theorem \cite{BC26}*{Theorem~3.7}, we can choose measurable vector-valued functions $a_1,\ldots,a_d$ so that each $a_j$ selects $F$ and $F \subsim \sum_{j=1}^d A_j$, where
    \[
        A_j(x) \coloneqq \KK \bigl( \{ a_j(x) \} \bigr).
    \]
    Using \Cref{thm:integralbasics}~(2) for quasi-subadditivity, we can estimate
    \[
        M_{W,\mathrm{cs}}^s F \subsim \sum_{j=1}^d M_{W,\mathrm{cs}}^s A_j.
    \]
    Thus
    \begin{align*}
        \bigl\|M_{W,\mathrm{cs}}^s F\bigr\|_{L_\KK^p}
            &\lesssim \sum_{j=1}^d\, \bigl\|M_{W,\mathrm{cs}}^s A_j\bigr\|_{L_{\KK}^p}
             \leq \sum_{j=1}^d\, \bigl\|M_{W}^s a_j\bigr\|_{L^p}\\
            &\lesssim \sum_{j=1}^d [W]_{\A_{p}^{s}}^{p/(p-s)}\,\|a_j\|_{L^p}
             \lesssim [W]_{\A_{p}^{s}}^{p/(p-s)}\,\|F\|_{L_\KK^p}. \qedhere
    \end{align*}
\end{proof}

\begin{cor}
    The set $\mathfrak{R}$ of rectangles on $\R^{n_1} \times \cdots \times \R^{n_\ell}$ is a full matrix Muckenhoupt basis with
    \[
        L_{p,s}(t) \lesssim_{d,s,p,n_1,\ldots,n_\ell} t^{\ell p/(p-s)}.
    \]
\end{cor}
\begin{proof}
    Following the argument of \cite{CS25}*{Lemma~6.1}, we see that
    \[
        \max_j \esssup_{x^1,\ldots,\widehat{x^j},\ldots,x^\ell}\,
        \Bigl[W\bigl(x^1,\ldots,x^{j-1}, \cdot, x^{j+1},\ldots,x^\ell\bigr)\Bigr]_{\A_{p}^{s}}
        \lesssim [W]_{\A_{p,\mathfrak{R}}^s}.
    \]
    Also, for $F \in L_\KK^p(W)$ and rectangles $R = Q^1 \times \cdots \times Q^\ell$, repeated application of \Cref{thm:quasifubini} gives
    \[
        \int_{R,L^s} F \approx \int_{Q^1, L^s} \cdots \int_{Q^\ell, L^s} F,
    \]
    hence
    \[
        M_{\mathfrak{R}}^s F \subsim \bigl(M_1^s \circ \cdots \circ M_\ell^s\bigr) F,
    \]
    where $M_j^s$ is the $L^s$ convex body maximal operator with respect to cubes on $\R^{n_j}$. The corollary now follows from \Cref{thm:cubesarebasis}.
\end{proof}

\end{section}

\begin{section}{Extrapolation}\label{sec:extrapolation}

    We now state our most general extrapolation theorem, which will be used to prove \Cref{thm:offdiagextrap,thm:aiextrap}.

\begin{thm}\label{thm:unification}
    Let $\mathcal{F}$ be a family of pairs of measurable convex set-valued functions $F,G\colon \R^n \rightarrow \KK$. Let $\XX$ be a family of matrix weights that is closed under multiplication by measurable scalar functions $h\colon \R^n \rightarrow (0,\infty)$. Let $\mathcal{B}$ be a full matrix Muckenhoupt basis. Fix $0 < p_0, q_0, r_0 \leq \infty$ and $0 < s \leq r_0$ with $s < \infty$. Suppose there exists a nondecreasing function $N$ such that
    \[
        \|W F\|_{L_\KK^{q_0}} \leq N\bigl([W]_{\A_{r_0,\BB}^s}\bigr)\,\|W G\|_{L_\KK^{p_0}}
    \]
    for all $(F,G) \in \mathcal{F}$ and all $W \in \A_{r_0,\BB}^s \cap \XX$. Then for all $0 < p, q, r < \infty$ with $s < r$ and
    \[
        \frac{1}{q_0} - \frac{1}{q} = \frac{1}{r_0} - \frac{1}{r} = \frac{1}{p_0} - \frac{1}{p},
    \]
    we have
    \[
        \|W F\|_{L_\KK^{q}} \leq N'\bigl([W]_{\A_{r,\BB}^s}\bigr)\,\|W G\|_{L_\KK^{p}}
    \]
    for all $(F,G) \in \mathcal{F}$ and all $W \in \A_{r,\BB}^s \cap \XX$, where
    \[
        N'(t) =
        \begin{cases}
            \displaystyle C\,N\Bigl(C\,t^{r/r_0}\,L_{r,s}(t)^{1-r/r_0}\Bigr)
                & r < r_0\\[.65em]
            \displaystyle N(t)
                & r = r_0\\[.65em]
            \displaystyle C\,N\Bigl(C\,t^{r_s'/r_{0,s}'}\,L_{r_s',s}(C\,t)^{1-r_s'/r_{0,s}'}\Bigr)
                & r > r_0
        \end{cases}
    \]
    for some $C = C(p_0,q_0,r_0,p,q,r,s,d,n)$.
\end{thm}

This is an off-diagonal extrapolation theorem with no Banach range restriction on any of the exponents, including on the RHS. This is in contrast to the usual statement of off-diagonal extrapolation where the RHS is restricted to be Banach (see \Cref{thm:offdiagextrap}, \cite{Duo11}*{Theorem~5.1}). This flexibility allows us to take a unified approach to \Cref{thm:offdiagextrap,thm:aiextrap}.

\Needspace*{5\baselineskip}
Also, we allow the hypothesis and conclusion to be restricted to a family $\XX$ of matrix weights. In the scalar case, this does not provide any extra freedom, but we will see later that this slight generalization is needed to prove multilinear extrapolation for separate matrix weights. This adds no extra difficulty to the proof.

Before proceeding with the proof, we need a technical lemma for the Rubio de Francia algorithm.

\begin{defn}
    $F\colon \R^n \rightarrow \KK$ is ellipsoid-valued with respect to a matrix weight $V$ if there exists $h\colon \R^n \rightarrow (0,\infty)$ such that
    \[
        F(x) = h(x) V(x)\,\overline{B(0,1)} \quad \text{a.e.}
    \]
\end{defn}

\begin{lemma}\label{evsum}
    If $\{ F_j \}_{j \in \N}$ is a family such that each $F_j$ is ellipsoid-valued with respect to a fixed matrix weight $V$ and $\sum_{j \in \N} |F_j(x)|^s < \infty$ a.e., then $\sum_{j \in \N,\,\ell^s} F_j$ is also ellipsoid-valued with respect to $V$.
\end{lemma}
\begin{proof}
    Write $F_j(x) = h_j(x) V(x) \,\overline{B(0,1)}$. By \Cref{thm:integralbasics} we have
    \[
        \sum_{j \in \N,\,\ell^s} F_j(x)
        = \sum_{j \in \N,\,\ell^s} h_j(x) V(x)\,\overline{B(0,1)}
        = V(x) \sum_{j \in \N,\,\ell^s} h_j(x)\,\overline{B(0,1)} \quad \text{a.e.}
    \]
    To conclude, we show
    \[
        \sum_{j \in \N,\,\ell^s} h_j(x)\,\overline{B(0,1)}
        = \biggl( \sum_{j \in \N} h_j(x)^s \biggr)^{1/s}\,\overline{B(0,1)},
    \]
    which suffices because $0 < \bigl( \sum_{j \in \N} h_j(x)^s \bigr)^{1/s} < \infty$ a.e. Fix $x$ and let $P$ denote the predual of $\sum_{j \in \N,\,\ell^s} h_j(x)\,\overline{B(0,1)}$. Then $w \in P$ if and only if
    \[
        \biggl( \sum_{j \in \N}\, \bigl|h_j(x)\,\overline{B(0,1)} \cdot w\bigr|^s \biggr)^{1/s}
        \leq 1,
        \qquad\text{or equivalently}\qquad
        \biggl( \sum_{j \in \N} h_j(x)^s \biggr)^{1/s} |w| \leq 1,
    \]
    and the polar of this set is clearly
    \[
        \Biggl\{ w : |w| \leq \biggl( \sum_{j \in \N} h_j(x)^s \biggr)^{1/s} \Biggr\}. \qedhere
    \]
\end{proof}

\begin{proof}[Proof of \Cref{thm:unification}]
    \textbf{Case 1:} $p < p_0$, $q < q_0$, $r < r_0$.\par\nobreak
    \noindent First assume $q_0, p_0 < \infty$. Given $W \in \A_{r,\BB}^s \cap \XX$, define
    \begin{align*}
        P_W H
            &\coloneqq \bigl|W M_\BB^s H\bigr|\,W^{-1}\,\overline{B(0,1)},\\
        \mathcal{R}
            &\coloneqq \sum_{j \in \N,\,\ell^s} 2^{-j}\,\|P_W\|_{L_\KK^r(W) \rightarrow L_\KK^r(W)}^{-j}\,P_W^j.
    \end{align*}
    We claim that $\| \mathcal{R} \|_{L_\KK^r(W) \rightarrow L_\KK^r(W)} \lesssim 1$. Indeed,
    \begin{align*}
        &\biggl\| \,\sum_{j \in \N,\,\ell^s}
            2^{-j}\,\|P_W\|_{L_\KK^r(W) \rightarrow L_\KK^r(W)}^{-j}\,P_W^j H
        \biggr\|_{L_\KK^r(W)}\\*
        &\qquad \approx
            \Biggl\|\,\biggl( \sum_{j \in \N}\,
                \Bigl| W\,2^{-j}\,\|P_W\|_{L_\KK^r(W) \rightarrow L_\KK^r(W)}^{-j}\,P_W^j H \Bigr|^s
            \biggr)^{1/s}\,\Biggr\|_{L^r}\\
        &\qquad =
            \biggl\| \sum_{j \in \N}\,
                \Bigl| W\,2^{-j}\,\|P_W\|_{L_\KK^r(W) \rightarrow L_\KK^r(W)}^{-j}\,P_W^j H \Bigr|^s
            \biggr\|_{L^{r/s}}^{1/s}\\
        &\qquad \leq
            \Biggl( \sum_{j \in \N}\,
                \biggl\|\,\Bigl| W\,2^{-j}\,\|P_W\|_{L_\KK^r(W) \rightarrow L_\KK^r(W)}^{-j}\,P_W^j H \Bigr|^s\,
                \biggr\|_{L^{r/s}}
            \Biggr)^{1/s}\\
        &\qquad \leq \|H\|_{L_\KK^r(W)}\,
            \biggl( \sum_{j \in \N} 2^{-js} \biggr)^{1/s}
            \lesssim \|H\|_{L_\KK^r(W)}.
    \end{align*}

    Now let $(F,G) \in \mathcal{F}$. We may assume $\|W G\|_{L_\KK^p} < \infty$, since otherwise there is nothing to prove. Let $\epsilon > 0$ and define
    \[
        \mathcal{R}\biggl(
            \Bigl(\bigl|W(\cdot) G(\cdot)\bigr|^{p/r} + \epsilon e^{-|\cdot|}\Bigr)\,
            W^{-1}(\cdot)\,\overline{B(0,1)}
        \biggr)(x)
        \eqqcolon h(x)^{q_0/(r(q_0-q))}\,W^{-1}(x)\,\overline{B(0,1)},
    \]
    where we used \Cref{evsum} to conclude that such a function $h$ exists. We claim $h$ has the following properties:
    \begin{enumerate}[topsep=.5em,itemsep=.5em,midpenalty=10000]
        \item $\displaystyle \int h^{q_0/(q_0-q)} \lesssim \int |W G|^p + \epsilon^r$,
        \item $\displaystyle |W G|^{p/r} \leq h^{q_0/(r(q_0-q))}$, and
        \item $\displaystyle
            \Bigl[h^{q_0/(r(q_0-q))}\,W^{-1}\Bigr]_{\A_{s,\BB}^s}
            \lesssim L_{r,s}\bigl([W]_{\A_{r,\BB}^s}\bigr)$.
    \end{enumerate}
    (1) follows from $\| \mathcal{R} \|_{L_\KK^r(W) \rightarrow L_\KK^r(W)} \lesssim 1$. (2) follows from $\mathcal{R}(H) \supset H$. For (3), observe that
    \begin{align*}
        M_\BB^s\bigl(\mathcal{R}(H)\bigr)(x)
            &= \KK \Biggl(
                \,\bigcup_{\substack{Q \in \BB\\ Q \ni x}}\,
                \biggl\langle \,\sum_{j \in \N,\,\ell^s}
                    2^{-j}\,\|P_W\|_{L_\KK^r(W) \rightarrow L_\KK^r(W)}^{-j}\,P_W^j H
                \biggr\rangle_{Q,s}\,
            \Biggr)\\[.2em]
            &\approx \KK \Biggl(
                \,\bigcup_{\substack{Q \in \BB\\ Q \ni x}}\,
                \sum_{j \in \N,\,\ell^s}
                \,\Bigl\langle 2^{-j}\,\|P_W\|_{L_\KK^r(W) \rightarrow L_\KK^r(W)}^{-j}\,P_W^j H \Bigr\rangle_{Q,s}\,
            \Biggr)\\[.2em]
            &\subset \sum_{j \in \N,\,\ell^s}
                2^{-j}\,\|P_W\|_{L_\KK^r(W) \rightarrow L_\KK^r(W)}^{-j}\,M_\BB^s\bigl(P_W^j H\bigr)(x)\\
            &\subset \sum_{j \in \N,\,\ell^s}
                2^{-j}\,\|P_W\|_{L_\KK^r(W) \rightarrow L_\KK^r(W)}^{-j}\,P_W\bigl(P_W^j H\bigr)(x)\\
            &\subset 2\,\|P_W\|_{L_\KK^r(W) \rightarrow L_\KK^r(W)}\,\mathcal{R}(H)(x)\\
            &\subset 2\,L_{r,s}\bigl([W]_{\A_{r,\BB}^s}\bigr)\,\mathcal{R}(H)(x),
    \end{align*}
    where we used \Cref{thm:quasifubini} pointwise a.e. Now by \Cref{a1characterization} we have (3). Also, note that $0 < h < \infty$ a.e., so $1 = h^{-1} h$ a.e., and we can estimate
    \begin{align*}
        \biggl( \int |W F|^q \biggr)^{1/q}
            &= \biggl( \int |W F|^q\,h^{-1} h \biggr)^{1/q}\\
            &\leq \biggl( \int |W F|^{q_0}\,h^{-q_0/q} \biggr)^{1/q_0}
                  \,\biggl( \int h^{q_0/(q_0-q)} \biggr)^{(q_0-q)/(q q_0)}
    \end{align*}
    and write
    \[
        h^{-1/q} W = W^{1-\theta}\,\Bigl(h^{-q_0/(r(q_0-q))}\,W\Bigr)^{\theta},
    \]
    where $\theta \coloneqq r(1/q - 1/q_0) = 1 - r/r_0$. Since $(1-\theta)/r = 1/r_0$, (3) and \Cref{thm:reversefactorization} give
    \[
        \bigl[h^{-1/q} W\bigr]_{\A_{r_0,\BB}^s}
        \lesssim [W]_{\A_{r,\BB}^s}^{r/r_0}\,
            L_{r,s}\bigl([W]_{\A_{r,\BB}^s}\bigr)^{1-r/r_0}.
    \]
    By our assumption on $\XX$, we have $h^{-1/q} W \in \XX$. Thus
    \[
        \biggl( \int |W F|^{q_0}\,h^{-q_0/q} \biggr)^{1/q_0}
        \leq N\biggl(
            C\,[W]_{\A_{r,\BB}^s}^{r/r_0}\,
            L_{r,s}\bigl([W]_{\A_{r,\BB}^s}\bigr)^{1-r/r_0}
        \biggr)\,
        \biggl( \int |W G|^{p_0}\,h^{-p_0/q} \biggr)^{1/p_0}.
    \]
    By (2), we have $|W G|^{p_0}\,h^{-p_0/q} \leq h^{p_0 q_0/(p(q_0-q))}\,h^{-p_0/q}$. We also have
    \begin{align*}
        p_0 \biggl( \frac{q_0}{p(q_0-q)} - \frac{1}{q} \biggr)
            &= \frac{p_0}{q} \biggl( \frac{q q_0}{p(q_0-q)} - 1 \biggr)
             = \frac{p_0}{q} \biggl( \frac{p_0}{p_0-p} - 1 \biggr)\\[.25em]
            &= \frac{p p_0}{q(p_0-p)} = \frac{q_0}{q_0-q}.
    \end{align*}
    Combining these observations with (1) gives
    \begin{align*}
        \|W F\|_{L_\KK^q}
            &\leq N\biggl(
                C\,[W]_{\A_{r,\BB}^s}^{r/r_0}\,
                L_{r,s}\bigl([W]_{\A_{r,\BB}^s}\bigr)^{1-r/r_0}
            \biggr)\,
            \biggl( \int h^{q_0/(q_0-q)} \biggr)^{1/p}\\[.25em]
            &\lesssim N\biggl(
                C\,[W]_{\A_{r,\BB}^s}^{r/r_0}\,
                L_{r,s}\bigl([W]_{\A_{r,\BB}^s}\bigr)^{1-r/r_0}
            \biggr)\,
            \biggl( \int |W G|^p + \epsilon^r \biggr)^{1/p},
    \end{align*}
    and now we can let $\epsilon \downarrow 0$.

    In the case $p_0 = \infty$ or $q_0 = \infty$, we follow essentially the same argument, interpreting $q_0/(q_0-q)$ as $1$ if $q_0 = \infty$, and making the usual replacement of certain integrals with $L^\infty$ norms. We leave the details to the reader.

    \smallskip
    \noindent\textbf{Case 2:} $p > p_0$, $q > q_0$, $r > r_0$.\par\nobreak
    \noindent Given $W \in \A_{r,\BB}^s \cap \XX$, define
    \[
        P_W' H \coloneqq \bigl|W^{-1} M_\BB^s(W H)\bigr|\,\overline{B(0,1)}.
    \]
    Also, define
    \[
        \mathcal{R}' \coloneqq \sum_{j \in \N,\,\ell^s}
            2^{-j}\,\|P_W'\|_{L_\KK^{r_s'} \rightarrow L_\KK^{r_s'}}^{-j}\,(P_W')^j.
    \]
    As in Case 1, we have $\|\mathcal{R}'\|_{L_\KK^{r_s'} \rightarrow L_\KK^{r_s'}} \lesssim 1$, where the spaces are now unweighted. Let $g \geq 0$ satisfy $\| g \|_{L^{q/(q-q_0)}} \leq 1$ and define
    \[
        (g')^{q/(r_s'(q-q_0))}\,\overline{B(0,1)}
        \coloneqq \mathcal{R}'\biggl(
            \Bigl(g^{q/(r_s'(q-q_0))} + e^{-|\cdot|}\Bigr)\,\overline{B(0,1)}
        \biggr).
    \]
    As in Case 1, this gives
    \begin{enumerate}[topsep=.5em,itemsep=.5em]
        \item $\displaystyle \int (g')^{q/(q-q_0)} \lesssim 1$,
        \item $g \leq g'$, and
        \item $\displaystyle
            \Bigl[(g')^{q/(r_s'(q-q_0))}\,W\Bigr]_{\A_{s,\BB}^s}
            \lesssim L_{r_s',s}\bigl(C\,[W]_{\A_{r,\BB}^s}\bigr)$.
    \end{enumerate}
    Now let $(F,G) \in \mathcal{F}$. By duality, it suffices to estimate
    \[
        \biggl( \int |W F|^{q_0}\,g' \biggr)^{1/q_0}
        = \biggl( \int\, \bigl|(g')^{1/q_0} W F\bigr|^{q_0} \biggr)^{1/q_0}.
    \]
    Write
    \[
        (g')^{1/q_0} W
        = \Bigl((g')^{q/(r_s'(q-q_0))}\,W\Bigr)^{1-\theta}\,W^\theta,
    \]
    where $\theta \coloneqq 1 - r_s'(1/q_0 - 1/q) = r_s'/r_{0,s}'$. Then
    \[
        \frac{1-\theta}{s} + \frac{\theta}{r}
        = \frac{1}{r}
          + \frac{r}{r-s} \biggl( \frac{1}{q_0} - \frac{1}{q} \biggr)
          - \frac{s}{r-s} \biggl( \frac{1}{q_0} - \frac{1}{q} \biggr)
        = \frac{1}{r_0}.
    \]
    It follows that
    \[
        \bigl[(g')^{1/q_0} W\bigr]_{\A_{r_0,\BB}^s}
        \lesssim L_{r_s',s}\bigl(C\,[W]_{\A_{r,\BB}^s}\bigr)^{1-r_s'/r_{0,s}'}\,
            [W]_{\A_{r,\BB}^s}^{r_s'/r_{0,s}'}.
    \]
    Since $(g')^{1/q_0} W \in \XX$, we obtain
    \[
        \biggl( \int |W F|^{q_0}\,g' \biggr)^{1/q_0}
        \leq N\biggl(
            C\,L_{r_s',s}\bigl(C\,[W]_{\A_{r,\BB}^s}\bigr)^{1-r_s'/r_{0,s}'}\,
            [W]_{\A_{r,\BB}^s}^{r_s'/r_{0,s}'}
        \biggr)\,
        \biggl( \int |W G|^{p_0}\,(g')^{p_0/q_0} \biggr)^{1/p_0}.
    \]
    Now we use H\"older's inequality with exponents $p/p_0$ and $p/(p-p_0)$ to estimate
    \begin{align*}
        \int |W G|^{p_0}\,(g')^{p_0/q_0}
            &\leq \biggl( \int |W G|^p \biggr)^{p_0/p}
                  \,\biggl( \int (g')^{p_0 p/(q_0(p-p_0))} \biggr)^{(p-p_0)/p}\\[.2em]
            &= \biggl( \int |W G|^p \biggr)^{p_0/p}
               \,\biggl( \int (g')^{q/(q-q_0)} \biggr)^{(p-p_0)/p}
             \lesssim \biggl( \int |W G|^p \biggr)^{p_0/p},
    \end{align*}
    which gives
    \[
        \|W F\|_{L_\KK^q}
        \lesssim N\Bigl(
            C\,L_{r_s',s}\bigl(C\,[W]_{\A_{r,\BB}^s}\bigr)^{1-r_s'/r_{0,s}'}\,
            [W]_{\A_{r,\BB}^s}^{r_s'/r_{0,s}'}
        \Bigr)\,\|W G\|_{L_\KK^p}. \qedhere
    \]
\end{proof}

    \Needspace*{8\baselineskip}
    We are now in a position to prove our main results. Both proofs apply \Cref{thm:unification} with a suitable choice of $s$. For \Cref{thm:offdiagextrap}, $s$ is determined by the exponents, while for \Cref{thm:aiextrap}, we take $s$ small depending on the weight characteristic.

    \begin{proof}[Proof of \Cref{thm:offdiagextrap}]
        Recall that
        \[
            [W]_{\A_{p,r}} = \sup_Q\,
            \Biggl( \fint_Q\,
                \biggl( \fint_Q\, \bigl\|W^{-1}(y) W(x)\bigr\|^{p'} \, dy \biggr)^{r/p'}
            \, dx \Biggr)^{1/r}.
        \]
        We can assume $p_0 \neq 1$ or $r_0 \neq \infty$, since otherwise there is nothing to prove. In this case, let $s \coloneqq 1/(1/r_0 + 1/p_0') < \infty$ so that $0 < s \leq r_0$, $r_{0,s}' = p_0'$, and therefore
        \[
            [W]_{\A_{p_0,r_0}} \approx [W]_{\A_{r_0}^s}.
        \]
        Thus, for $0 < p,q,r < \infty$ with
        \[
            \frac{1}{p_0} - \frac{1}{p}
            = \frac{1}{q_0} - \frac{1}{q}
            = \frac{1}{r_0} - \frac{1}{r}
        \]
        and $s < r$, \Cref{thm:unification} gives
        \[
            \|W F\|_{L_\KK^{q}} \leq N'\bigl([W]_{\A_{r}^s}\bigr)\,\|W G\|_{L_\KK^{p}}
        \]
        for $(F,G) \in \mathcal{F}$. Now note that
        \[
            s = \frac{1}{\tfrac{1}{r_0} + \tfrac{1}{p_0'}}
            = \frac{1}{\tfrac{1}{r} + \tfrac{1}{p'}}
        \]
        and, if $p > 1$, we have $s < r$ and $r_s' = p'$, so $[W]_{\A_{r}^s} \approx [W]_{\A_{p,r}}$. If $r < r_0$, we use \Cref{thm:cubesarebasis} and the expression for $N'$ from \Cref{thm:unification} to get
        \[
            N'(t) \leq C\,N\Bigl(
                C\,t^{r/r_0 + (1-r/r_0)\,r/(r-s)}
            \Bigr).
        \]
        We can compute
        \begin{align*}
            \frac{r}{r_0} + \biggl(1-\frac{r}{r_0}\biggr)\,\frac{r}{r-s}
                &= \frac{r}{r_0} + \biggl(\frac{1}{r}-\frac{1}{r_0}\biggr)\,\frac{r p'}{s}\\
                &= \frac{r}{r_0} + \biggl(\frac{1}{r}-\frac{1}{r_0}\biggr)\,(p' + r)\\
                &= 1 + \biggl(\frac{1}{r} - \frac{1}{r_0}\biggr)\,p'\\
                &= 1 + \biggl(\frac{1}{p_0'} - \frac{1}{p'}\biggr)\,p'
                 = \frac{p'}{p_0'}.
        \end{align*}
        If $r > r_0$, \Cref{thm:unification} gives
        \[
            N'(t) \leq C\,N\Bigl(
                C\,t^{r_s'/r_{0,s}' + (1-r_s'/r_{0,s}')\,r_s'/(r_s'-s)}
            \Bigr),
        \]
        and the same analysis gives
        \[
            \frac{r_s'}{r_{0,s}'}
            + \biggl(1-\frac{r_s'}{r_{0,s}'}\biggr)\,\frac{r_s'}{r_s'-s}
            = \frac{r}{r_0}. \qedhere
        \]
    \end{proof}

    \Needspace*{13\baselineskip}
    \begin{proof}[Proof of \Cref{thm:aiextrap}]
        Given $W \in A_{p,\infty}$, we can choose $k = k\bigl([W]_{A_{p,\infty}}\bigr) \in \N$ such that $2^{k-1} <\nobreak [W]_{A_{p,\infty}} \leq\nobreak 2^k$. The proof of \cite{BYYH26}*{Proposition~4.1}, keeping track of the constants, gives $\delta = \delta(n,d,p,p_0,k) \in (0,\min(p_0,p))$ such that
        \[
            [W]_{\A_{p}^\delta} \leq M\bigl([W]_{A_{p,\infty}}\bigr),
        \]
        where $M = M_{p,d,n}$ is nondecreasing. Our hypothesis and the inequality $[V]_{A_{p_0,\infty}} \leq [V]_{\A_{p_0}^\delta}^{p_0}$ give
        \[
            \|V F\|_{L_\KK^{p_0}}
                \leq N\bigl([V]_{A_{p_0,\infty}}\bigr)\,\|V G\|_{L_\KK^{p_0}}
                \leq N\bigl([V]_{\A_{p_0}^\delta}^{p_0}\bigr)\,\|V G\|_{L_\KK^{p_0}}
        \]
        for all $V \in \A_{p_0}^\delta$ and $(F,G) \in \FF$, so by \Cref{thm:unification} there is a nondecreasing $P_k = P_{n,d,p,p_0,N,\delta}$ so that
        \[
            \|W F\|_{L_\KK^{p}}
                \leq P_k\bigl([W]_{\A_{p}^\delta}\bigr)\,\|W G\|_{L_\KK^{p}}
                \leq P_k\Bigl(M\bigl([W]_{A_{p,\infty}}\bigr)\Bigr)\,\|W G\|_{L_\KK^{p}},
        \]
        and therefore we can take
        \[
            N'(t) = \max_{\substack{k \in \N\\ 2^{k-1} < t}} P_k\bigl(M(t)\bigr),
        \]
        where we take the max to guarantee that $N'$ is nondecreasing.
    \end{proof}

    \begin{rem}\label{rem:aiextrapspecialcase}
        As mentioned in \Cref{intro}, the $\C^d$-valued version of \Cref{thm:aiextrap} follows from \cite{KLN26}*{Theorem~7.1}. Indeed, taking $m=1$ gives the $\C^d$-valued version of the case $p=q=r$, $\BB = \{ \text{cubes on } \R^n \}$ of \Cref{thm:unification}, and this is enough for the above proof of \Cref{thm:aiextrap} to go through in this special case.
    \end{rem}

\end{section}

\begin{section}{Applications}\label{sec:applications}

    As in the scalar case, extrapolation immediately bootstraps to vector-valued extrapolation. We illustrate this in the diagonal case, although similar statements hold for off-diagonal estimates.

\begin{cor}\label{thm:vvextrap}
    Let $\BB$ be a full matrix Muckenhoupt basis, let $0 < s \leq p_0 \leq \infty$ with $s < \infty$, and let $\mathcal{F}$ be a family of pairs. Suppose there exists a nondecreasing function $N$ such that
    \[
        \|W F\|_{L_{\KK}^{p_0}}
        \leq N\bigl([W]_{\A_{p_0,\BB}^s}\bigr)\,\|W G\|_{L_{\KK}^{p_0}}
    \]
    for all $(F,G) \in \mathcal{F}$ and all $W \in \A_{p_0,\BB}^s$. Then for $s < p,q < \infty$ there exists a nondecreasing function $N' = N'_{p_0,p,q,s,n,d,\BB,N}$ such that
    \[
        \biggl\| W \sum_{j \in \N,\,\ell^q} F_j \biggr\|_{L_{\KK}^p}
        \leq N'\bigl([W]_{\A_{p,\BB}^s}\bigr)\,
        \biggl\| W \sum_{j \in \N,\,\ell^q} G_j \biggr\|_{L_{\KK}^p}
    \]
    for all $\{ (F_j, G_j) \}_{j \in \N} \subset \mathcal{F}$ and all $W \in \A_{p,\BB}^s$.
\end{cor}
\begin{proof}
    Extrapolate once using \Cref{thm:unification} to get
    \[
        \|W F_j\|_{L_{\KK}^{q}}
        \leq M\bigl([W]_{\A_{q,\BB}^s}\bigr)\,\|W G_j\|_{L_{\KK}^{q}},
    \]
    where $M$ is nondecreasing. Now note that
    \begin{align*}
        \biggl\| W \sum_{j \in \N,\,\ell^q} F_j \biggr\|_{L_{\KK}^q}^q
            &= \biggl\| \sum_{j \in \N,\,\ell^q} W F_j \biggr\|_{L_{\KK}^q}^q
             \approx \Biggl\|\,\biggl( \sum_{j \in \N} |W F_j|^q \biggr)^{1/q}\,\Biggr\|_{L^q}^q\\[.2em]
            &= \sum_{j \in \N} \|W F_j\|_{L_{\KK}^q}^q
             \leq M\bigl([W]_{\A_{q,\BB}^s}\bigr)^q \sum_{j \in \N} \|W G_j\|_{L_{\KK}^q}^q\\[.2em]
            &\approx M\bigl([W]_{\A_{q,\BB}^s}\bigr)^q\,
                \biggl\| W \sum_{j \in \N,\,\ell^q} G_j \biggr\|_{L_{\KK}^q}^q.
    \end{align*}
    Now extrapolate again to get
    \[
        \biggl\| W \sum_{j \in \N,\,\ell^q} F_j \biggr\|_{L_{\KK}^p}
        \leq N'\bigl([W]_{\A_{p,\BB}^s}\bigr)\,
        \biggl\| W \sum_{j \in \N,\,\ell^q} G_j \biggr\|_{L_{\KK}^p}. \qedhere
    \]
\end{proof}

\Needspace*{5\baselineskip}
The same argument applies to $A_\infty$ extrapolation.

\begin{cor}\label{thm:aivvextrap}
    Let $\mathcal{F}$ be a family of pairs of measurable convex set-valued functions $F,G\colon \R^n \rightarrow \KK$. Fix $0 < p_0 < \infty$. Suppose there exists a nondecreasing function $N$ such that
    \[
        \|W F\|_{L_\KK^{p_0}}
        \leq N\bigl([W]_{A_{p_0,\infty}}\bigr)\,\|W G\|_{L_\KK^{p_0}}
    \]
    for all $(F,G) \in \mathcal{F}$ and all $W \in A_{p_0,\infty}$. Then for all $0 < p,q < \infty$ there exists a nondecreasing function $N' = N'_{p_0,p,q,n,d,N}$ such that
    \[
        \biggl\| W \sum_{j \in \N,\,\ell^q} F_j \biggr\|_{L_\KK^{p}}
        \leq N'\bigl([W]_{A_{p,\infty}}\bigr)\,
        \biggl\| W \sum_{j \in \N,\,\ell^q} G_j \biggr\|_{L_\KK^{p}}
    \]
    for all $\{ (F_j,G_j) \}_{j \in \N} \subset \mathcal{F}$ and all $W \in A_{p,\infty}$.
\end{cor}
\begin{proof}
    The proof is the same as that of \Cref{thm:vvextrap}.
\end{proof}

Vector-valued extrapolation provides vector-valued estimates on the $s$-dependent maximal operator of Christ--Goldberg type
\[
    M_{W,\BB}^s f(x)
    \coloneqq \sup_{\substack{Q \in \BB\\ Q \ni x}}\,
        \biggl( \fint_Q\, \bigl|W(x) W^{-1}(y) f(y)\bigr|^s \, dy \biggr)^{1/s},
    \qquad 0 < s < \infty.
\]
For $s=1$ and the basis of cubes, Kakaroumpas and Soler i Gibert \cite{KS26}*{Theorem~1} proved the $\ell^q$-valued estimate by a similar argument. For simplicity, we state the mixed-norm estimate for two nested sums. The argument extends to any finite number of nested sums.

\begin{cor}\label{thm:vvmaximalbounds}
    Let $\BB$ be a full matrix Muckenhoupt basis and fix $0 < s < q_1 \leq \infty$ and $s < p, q_2 < \infty$. Then there exists a nondecreasing function $N = N_{p,q_1,q_2,s,n,d,\BB}$ such that
    \[
        \Biggl\|\,\biggl[ \sum_{j \in \N}
            \,\Bigl( \sum_{i \in \N} M_{W,\BB}^s(f_{i,j})^{q_1} \Bigr)^{q_2/q_1}
        \biggr]^{1/q_2}\,\Biggr\|_{L^p}
        \leq N\bigl([W]_{\A_{p,\BB}^s}\bigr)\,
        \Biggl\|\,\biggl[ \sum_{j \in \N}
            \,\Bigl( \sum_{i \in \N} |f_{i,j}|^{q_1} \Bigr)^{q_2/q_1}
        \biggr]^{1/q_2}\,\Biggr\|_{L^p}
    \]
    for every $W \in \A_{p,\BB}^s$ and every family $\{f_{i,j}\}_{i,j \in \N}$ of functions from $\R^n$ to $\R^d$. When $q_1 = \infty$, we use the usual modification of the estimate.
\end{cor}
\begin{proof}
    First suppose $q_1 < \infty$. Let $F_{i,j} \coloneqq \KK (\{ f_{i,j} \})$. We have the pointwise equivalences
    \begin{align*}
        \biggl| W(x) \sum_{j \in \N,\,\ell^{q_2}} \, \sum_{i \in \N,\,\ell^{q_1}}
            M_\BB^s\bigl(W^{-1} F_{i,j}\bigr)(x) \biggr|
            &\approx \Biggl[ \sum_{j \in \N}\,
                \biggl( \sum_{i \in \N} M_{W,\BB}^s(f_{i,j})(x)^{q_1} \biggr)^{q_2/q_1}
            \Biggr]^{1/q_2}\\
        \intertext{and}
        \biggl| \sum_{j \in \N,\,\ell^{q_2}} \, \sum_{i \in \N,\,\ell^{q_1}} F_{i,j}(x) \biggr|
            &\approx \Biggl[ \sum_{j \in \N}\,
                \biggl( \sum_{i \in \N}\, \bigl|f_{i,j}(x)\bigr|^{q_1} \biggr)^{q_2/q_1}
            \Biggr]^{1/q_2},
    \end{align*}
    so combining these equivalences with \Cref{def:mmb} and two applications of \Cref{thm:vvextrap}~gives
    \begin{align*}
        &\Biggl\|\,\biggl[ \sum_{j \in \N}
            \,\Bigl( \sum_{i \in \N} M_{W,\BB}^s(f_{i,j})^{q_1} \Bigr)^{q_2/q_1}
        \biggr]^{1/q_2}\,\Biggr\|_{L^p}\\
            &\qquad \approx \biggl\| W \sum_{j \in \N,\,\ell^{q_2}} \, \sum_{i \in \N,\,\ell^{q_1}}
                M_\BB^s\bigl(W^{-1} F_{i,j}\bigr) \biggr\|_{L_{\KK}^p}
             \lesssim N\bigl([W]_{\A_{p,\BB}^s}\bigr)\,
                \biggl\| W \sum_{j \in \N,\,\ell^{q_2}} \, \sum_{i \in \N,\,\ell^{q_1}}
                W^{-1} F_{i,j} \biggr\|_{L_{\KK}^p}\\[.25em]
            &\qquad = N\bigl([W]_{\A_{p,\BB}^s}\bigr)\,
                \biggl\| \sum_{j \in \N,\,\ell^{q_2}} \, \sum_{i \in \N,\,\ell^{q_1}}
                F_{i,j} \biggr\|_{L_{\KK}^p}
             \approx N\bigl([W]_{\A_{p,\BB}^s}\bigr)\,
                \Biggl\|\,\biggl[ \sum_{j \in \N}
                \,\Bigl( \sum_{i \in \N} |f_{i,j}|^{q_1} \Bigr)^{q_2/q_1}
            \biggr]^{1/q_2}\,\Biggr\|_{L^p}.
    \end{align*}
    If $q_1 = \infty$, we follow the same argument, except we replace $\sum_{i \in \N,\,\ell^{q_1}} V_i$ with $\KK\bigl(\bigcup_{i \in \N} V_i\bigr)$, use
    \[
        \KK\biggl( \bigcup_{i \in \N} M_\BB^s(F_{i,j}) \biggr)
        \subset M_\BB^s\Biggl( \KK\biggl( \bigcup_{i \in \N} F_{i,j} \biggr) \Biggr),
    \]
    and only use \Cref{thm:vvextrap} once to deal with $\sum_{j \in \N,\,\ell^{q_2}}$.
\end{proof}

In \cite{BHYY26}*{Theorem~3.28}, Bu, Hyt\"onen, Yang, and Yuan proved an equivalence of Triebel--Lizorkin-type sequence spaces for matrix $A_{p,\infty}$ weights. We use the preceding maximal estimates to extend this equivalence to the vector-valued setting. We treat only the homogeneous~case.
\Needspace*{6\baselineskip}
\begin{defn}
    Let $\DD$ be a dyadic grid on $\R^n$, $s \in \R$, $0 < p < \infty$, $0 < q \leq \infty$, $\tau \geq 0$, and $0 < r < \infty$. Let $W \in A_{p,\infty}$ be a matrix weight with reducing operators $\{ A_Q \}_{Q \in \DD}$. Given a sequence $\vec{t} = \{ \vec{t}_{Q,j} \}_{Q \in \DD,\,j \in \N} \subset \R^d$, we define
    \begin{align*}
        \bigl\|\vec{t}\bigr\|_{\dot{f}_{p,q}^{s,\tau}(W; \ell^r)}
            &\coloneqq \sup_{P \in \mathcal D} |P|^{-\tau}\,
            \Biggerl\|\,
                \Biggerl( \sum_{j \in \N}\,
                    \Biggl( \sum_{\substack{Q \in \mathcal D\\ Q \subset P}}\,
                        \biggl( \frac{\bigl|W(\cdot)\vec t_{Q,j}\bigr|}{|Q|^{s/n+1/2}} \biggr)^q
                        \,1_Q(\cdot)
                    \Biggr)^{r/q}
                \Biggerr)^{1/r}
            \,\Biggerr\|_{L^p}\\
        \intertext{and}
        \bigl\|\vec{t}\bigr\|_{\dot{f}_{p,q}^{s,\tau}(\mathbb{A}; \ell^r)}
            &\coloneqq \sup_{P \in \mathcal D} |P|^{-\tau}\,
            \Biggerl\|\,
                \Biggerl( \sum_{j \in \N}\,
                    \Biggl( \sum_{\substack{Q \in \mathcal D\\ Q \subset P}}\,
                        \biggl( \frac{\bigl|A_Q \vec t_{Q,j}\bigr|}{|Q|^{s/n+1/2}} \biggr)^q
                        \,1_Q(\cdot)
                    \Biggr)^{r/q}
                \Biggerr)^{1/r}
            \,\Biggerr\|_{L^p}
    \end{align*}
    with the usual modification for $q=\infty$.
\end{defn}

\begin{cor}\label{thm:triebellizorkinequiv}
    Let $\DD$ be a dyadic grid, $s \in \R$, $0 < p < \infty$, $0 < q \leq \infty$, $\tau \geq 0$, and $0 < r < \infty$. If $W \in A_{p,\infty}$, then
    \[
        \bigl\|\vec{t}\bigr\|_{\dot{f}_{p,q}^{s,\tau}(W; \ell^r)}
        \approx_{[W]_{A_{p,\infty}}} \bigl\|\vec{t}\bigr\|_{\dot{f}_{p,q}^{s,\tau}(\mathbb{A}; \ell^r)}.
    \]
\end{cor}
\begin{proof}
    For $\gtrsim$, let $S_Q \coloneqq \bigl\{ x \in Q : \|A_Q W^{-1}(x)\| \lesssim_{[W]_{A_{p,\infty}}} 1 \bigr\}$. For a sufficiently large implicit constant, $|S_Q| \geq \frac{1}{2} |Q|$ \cite{BYYH26}*{Corollary~3.9}. Thus, for any $\sigma > 0$,
    \[
        1_Q(x)\,\bigl|A_Q \vec{t}_{Q,j}\bigr|
        \lesssim_{[W]_{A_{p,\infty}}} M_{\mathrm{sc}}^\sigma\Bigl(\bigl|W(\cdot) \vec{t}_{Q,j}\bigr|\,1_Q\Bigr)(x).
    \]
    For $\sigma < \min(p,q,r)$, the $L^p\bigl(\R^n; \ell^r(\ell^q)\bigr)$ boundedness of $M_{\mathrm{sc}}^\sigma$ proves $\gtrsim$.

    For $\lesssim$, by the proof of \cite{BYYH26}*{Proposition~4.1}, keeping track of the constants, there exists $\sigma = \sigma\bigl([W]_{A_{p,\infty}},n,d,p,q,r\bigr) \in \bigl(0,\min(p,q,r)\bigr)$ small enough so that $[W]_{\A_p^\sigma} \leq C_{p,d,n}\bigl([W]_{A_{p,\infty}}\bigr)$. For $x \in Q \in \DD$,
    \begin{align*}
        \bigl|W(x) \vec{t}_{Q,j}\bigr|
            &= \bigl|W(x) A_Q^{-1} A_Q \vec{t}_{Q,j}\bigr|
             \leq \bigl\|W(x) A_Q^{-1}\bigr\|\,\bigl|A_Q \vec{t}_{Q,j}\bigr|\\
            &\lesssim_{[W]_{A_{p,\infty}}}
                \biggl( \fint_Q\, \bigl\|W(x) W(y)^{-1}\bigr\|^\sigma \, dy \biggr)^{1/\sigma}
                \,\bigl|A_Q \vec{t}_{Q,j}\bigr|\\
            &\lesssim_\sigma \sum_{i=1}^d M_W^\sigma\Bigl(1_Q\,\bigl|A_Q \vec{t}_{Q,j}\bigr|\,e_i\Bigr)(x).
    \end{align*}
    The estimate $\lesssim$ now follows from \Cref{thm:vvmaximalbounds} with $s=\sigma$, $q_1 = q$, and $q_2 = r$.
\end{proof}

\begin{cor}\label{thm:aisflowerbound}
    Let $\DD$ be a dyadic grid on $\R^n$ and fix $0 <\nobreak p,q <\nobreak \infty$. Then there exists a nondecreasing function $N = N_{p,q,n,d}$ such that
    \begin{equation}\label{eq:aisflowerboundfinal}
        \Biggl\|\,\biggl( \sum_{j \in \N} |W f_j|^q \biggr)^{1/q}\,\Biggr\|_{L^p}
        \leq N\bigl([W]_{A_{p,\infty}}\bigr)\,
        \Biggl\|\,\biggl( \sum_{j \in \N}
            \,\Bigl[ \sum_{Q \in \DD} |W \Delta_Q f_j|^2 \Bigr]^{q/2}
        \biggr)^{1/q}\,\Biggr\|_{L^p}
    \end{equation}
    for every $W \in A_{p,\infty}$ and every sequence $\{ f_j \}_{j \in \N}$ of functions $f_j\colon \R^n \rightarrow \R^d$ that are finite sums of Haar functions.
\end{cor}
\begin{proof}
    Let $W \in A_{2,\infty}$ and $\{ A_Q \}_{Q \in \DD}$ be its reducing operators of order $2$. By \cite{Isr21}*{\mbox{Theorem~3.1}}, keeping track of the constants in its proof, we have
    \[
        \int_{\R^n}\, \sum_{Q \in \DD} \bigl|A_Q^{-1} \Delta_Q g\bigr|^2
        \lesssim_{[W]_{A_{2,\infty}}} \bigl\|W^{-1} g\bigr\|_{L^2}^2
    \]
    for $g \in L^2(W^{-1})$, and by duality
    \[
        \|W f\|_{L^2}^2
        \lesssim_{[W]_{A_{2,\infty}}} \int_{\R^n}\, \sum_{Q \in \DD} |A_Q \Delta_Q f|^2
        = \int_{\R^n}\, \sum_{Q \in \DD}\, \sum_{R \in \operatorname{ch}(Q)}
            1_R\,\bigl|A_Q \langle \Delta_Q f \rangle_R\bigr|^2
    \]
    when $f$ is a finite sum of Haar functions, where we used that $\Delta_Q f$ is constant on $R \in \operatorname{ch}(Q)$. Now, note that for $R \in \operatorname{ch}(Q)$, $\|A_Q A_R^{-1}\| \lesssim_{[W]_{A_{2,\infty}}} 1$ (see \cite{BYYH26}*{Proposition~6.5}, again keeping track of the constants), which gives
    \begin{align*}
        \|W f\|_{L^2}^2
            &\lesssim_{[W]_{A_{2,\infty}}} \int_{\R^n}\, \sum_{Q \in \DD}\, \sum_{R \in \operatorname{ch}(Q)}
                1_R\,\bigl|A_R \langle \Delta_Q f \rangle_R\bigr|^2\\
            &\approx \int_{\R^n}\, \sum_{Q \in \DD}\, \sum_{R \in \operatorname{ch}(Q)}
                1_R\,|W \Delta_Q f|^2
             = \int_{\R^n}\, \sum_{Q \in \DD} |W \Delta_Q f|^2.
    \end{align*}
    This gives \eqref{eq:aisflowerboundfinal} in the case $p=2$ with no $\ell^q$ sum. Now we apply \Cref{thm:aivvextrap} to the family of pairs of the form 
    \[
        \biggl( \KK(\{ f \}),\,
            \sum_{Q \in \DD,\,\ell^2} \KK(\{ \Delta_Q f \}) \biggr),
    \]
    where $f$ ranges over finite sums of Haar functions.
\end{proof}

Off-diagonal extrapolation can be used to prove multilinear extrapolation for separate $\A_p$ weights, similar to the scalar case covered in \cite{Duo11}*{Theorem~6.1}. It is important to note that the sharp condition for matrix-weighted estimates on the multilinear maximal operator is a joint condition on an $m$-tuple of matrix weights that is strictly weaker than separate $\A_p$ conditions on each weight \cite{KN26}.

Extrapolation for this larger class of weight tuples was achieved for scalar weights in \cite{LMO20} and further developed in \cites{LMM+21,Nie19}, with the original proof using off-diagonal extrapolation and \cite{Nie19} using a multilinear Rubio de Francia algorithm. Kakaroumpas, Lappas, and Nieraeth \cite{KLN26} proved the matrix-weighted extension of this result for the basis of cubes with a different method. The off-diagonal proof of the scalar theorem requires a change of measure, which doesn't translate so easily to the matrix weight setting, so our extrapolation theorems would require further development in this direction to give an off-diagonal proof of this result. However, we can prove extrapolation with separate matrix $\A_p$ weights as a direct consequence of \Cref{thm:unification}.

\begin{cor}\label{thm:multivar}
    Let $\BB$ be a full matrix Muckenhoupt basis and let $d_1,\ldots,d_m \in \N_{>0}$. Set $d \coloneqq \prod_j d_j$. Let $\mathcal{F}$ be a family of $(m+1)$-tuples $(F,F_1,\ldots,F_m)$, where $F_j\colon \R^n \rightarrow \KK^{d_j}$ and $F\colon \R^n \rightarrow \KK^d$ are measurable. Suppose that for some $\vec{q} = (q_1,\ldots,q_m)$ with $1 \leq q_1,\ldots,q_m \leq \infty$ there exists a function $N$, nondecreasing in each variable, such that
    \[
        \|W F\|_{L_{\KK^d}^q}
        \leq N\Bigl([W_1]_{\A_{q_1,\BB}}, \ldots, [W_m]_{\A_{q_m,\BB}}\Bigr)\,
        \prod_{j=1}^m \|W_j F_j\|_{L_{\KK^{d_j}}^{q_j}}
    \]
    for every $(F,F_1,\ldots,F_m) \in \mathcal{F}$ and every choice of weights $W_j \in \A_{q_j,\BB}$, $j=1,\ldots,m$, where
    \[
        \frac{1}{q} = \sum_{j=1}^m \frac{1}{q_j},
        \qquad W \coloneqq \bigotimes_{j=1}^m W_j.
    \]
    Then for every $\vec{p} =\nobreak (p_1,\ldots,p_m)$ with $1 < p_1,\ldots,p_m < \infty$ there exists a function $N' =\nobreak N'_{\vec{q},\vec{p},n,d,\BB,N}$, nondecreasing in each variable, such that
    \[
        \|W F\|_{L_{\KK^d}^p}
        \leq N'\Bigl([W_1]_{\A_{p_1,\BB}}, \ldots, [W_m]_{\A_{p_m,\BB}}\Bigr)\,
        \prod_{j=1}^m \|W_j F_j\|_{L_{\KK^{d_j}}^{p_j}}
    \]
    for every $(F,F_1,\ldots,F_m) \in \mathcal{F}$ and every choice of weights $W_j \in \A_{p_j,\BB}$, $j=1,\ldots,m$, where
    \[
        \frac{1}{p} = \sum_{j=1}^m \frac{1}{p_j}.
    \]
\end{cor}
\begin{proof}
    Define
    \begin{align*}
        \widecheck{W_j}
            &\coloneqq \biggl( \bigotimes_{k=1}^{j-1} I_{d_k \times d_k} \biggr)
                \otimes W_j \otimes \biggl( \,\bigotimes_{k=j+1}^m I_{d_k \times d_k} \biggr),\\[-2pt]
        \widehat{W_j}
            &\coloneqq \biggl( \bigotimes_{k=1}^{j-1} W_k \biggr)
                \otimes I_{d_j \times d_j} \otimes \biggl( \,\bigotimes_{k=j+1}^m W_k \biggr).
    \end{align*}
    Observe that $W = \widecheck{W_j}\,\widehat{W_j}$, $[ W_j ]_{\A_{p_j,\BB}} = \bigl[\widecheck{W_j}\bigr]_{\A_{p_j,\BB}}$, and that for $(F,F_1,\ldots,F_m) \in \mathcal{F}$ we have
    \[
        \bigl\|\widecheck{W_j}\,\widehat{W_j} F\bigr\|_{L_{\KK^d}^q}
        \leq N\Bigl([W_1]_{\A_{q_1,\BB}}, \ldots, [W_m]_{\A_{q_m,\BB}}\Bigr)\,
        \prod_{k \neq j} \|W_k F_k\|_{L_{\KK^{d_k}}^{q_k}}\;\|W_{j} F_{j}\|_{L_{\KK^{d_j}}^{q_{j}}}.
    \]
    Now we fix $F_1,\ldots,F_{m-1}, W_1,\ldots,W_{m-1}$ and consider the family of pairs
    \[
        \mathcal{G} \coloneqq \biggl\{
            \Bigl( \widehat{W_m} F,\, \KK^d \bigl(\overline{B(0,1)} \otimes F_m\bigr) \Bigr)
            : (F, F_1,\ldots,F_{m-1}, F_m) \in \mathcal{F}
        \biggr\}.
    \]
    Note that we replaced $F_m$ with $\KK^d \bigl(\overline{B(0,1)} \otimes F_m\bigr)$ so that both functions take values in $\KK^d$. Also, $\widehat{W_m}$ only depends on $W_1,\ldots,W_{m-1}$, which are fixed. Let $\XX$ consist of the weights $\bigl(\bigotimes_{k=1}^{m-1} I_{d_k \times d_k}\bigr) \otimes U$, where $U$ is a $d_m \times d_m$ matrix weight. By our assumption on $\mathcal{F}$, we have
    \[
        \bigl\|V \tilde{F}\bigr\|_{L_{\KK^d}^q}
        \leq N\Bigl([W_1]_{\A_{q_1,\BB}}, \ldots, [W_{m-1}]_{\A_{q_{m-1},\BB}}, [V]_{\A_{q_m,\BB}}\Bigr)\,
        \prod_{j=1}^{m-1} \|W_j F_j\|_{L_{\KK^{d_j}}^{q_j}}\;\bigl\|V \tilde{G}\bigr\|_{L_{\KK^d}^{q_m}}
    \]
    for $V \in \A_{q_m,\BB} \cap \XX$ and $(\tilde{F},\tilde{G}) \in \mathcal{G}$. An application of \Cref{thm:unification} with our choice of $\XX$, $\mathcal{G}$ as the family of pairs, $s=1$, $p_0 = r_0 = q_m$, and $q_0 = q$ gives
    \begin{align*}
        \|W F\|_{L_{\KK^d}^{\tilde{q}}}
            &= \bigl\|\widecheck{W_m}\,\widehat{W_m} F\bigr\|_{L_{\KK^{d}}^{\tilde{q}}}\\
            &\leq \tilde{N}\Bigl(
                [W_1]_{\A_{q_1,\BB}}, \ldots, [W_{m-1}]_{\A_{q_{m-1},\BB}}, [W_m]_{\A_{\tilde{q}_m,\BB}}
            \Bigr)\,
            \prod_{j=1}^{m-1} \|W_j F_j\|_{L_{\KK^{d_j}}^{q_j}}\;
            \|W_{m} F_{m}\|_{L_{\KK^{d_m}}^{\tilde{q}_{m}}}
    \end{align*}
    for any $1 < \tilde{q}_m < \infty$ and $1/\tilde{q} = \sum_{j=1}^{m-1} 1/q_j + 1/\tilde{q}_m$, where $\tilde{N}$ is also nondecreasing in each variable. Iterating this argument another $m-1$ times in the other slots gives the corollary.
\end{proof}

\end{section}

\end{document}